\documentclass[11pt, oneside]{amsart} 

\usepackage[english]{babel} 
\usepackage{graphics,color,pgf}
\usepackage{epsfig}
\usepackage[ansinew]{inputenc}
\usepackage[all]{xy}
\usepackage{tikz-cd}
\usepackage{bbm}
\usetikzlibrary{matrix,arrows,decorations.pathmorphing}
\newdir{ >}{!/8pt/@{}*@{>}}
\usepackage{amssymb, amsmath,amsthm, mathtools, amscd}
\usepackage{mathrsfs}
\usepackage[margin=1.5in]{geometry}
\usepackage{tikz}
\usepackage{stmaryrd}
\usetikzlibrary{automata, arrows.meta, positioning}
\usepackage[pagebackref, pdfborder={0 0 0}
  ,urlcolor=black,hypertexnames=false]{hyperref}

\usepackage[margin=1.5in]{geometry}
  
\makeatletter
\newtheorem*{rep@theorem}{\rep@title}
\newcommand{\newreptheorem}[2]{%
\newenvironment{rep#1}[1]{%
 \def\rep@title{#2 \ref{##1}}%
 \begin{rep@theorem}}%
 {\end{rep@theorem}}}
\makeatother

\newtheorem{intro_thm}{Theorem}
\newtheorem{intro_cor}[intro_thm]{Corollary}

\newtheorem{lemma}{Lemma}[section]
\newtheorem{thm}[lemma]{Theorem} 
\newtheorem{prop}[lemma]{Proposition}

\theoremstyle{definition}
\newtheorem{defn}[lemma]{Definition}
\newtheorem{es}[lemma]{Example}
\newtheorem{setup}[lemma]{Setup}

\theoremstyle{remark}
\newtheorem{oss}[lemma]{Remark}

\newtheoremstyle{TheoremNum}
        {0.2 cm}{0.2 cm}              
        {\itshape}                      
        {}                              
        {}                     
        {.}                             
        { }                             
        {\thmname{\bfseries #1}\thmnote{ \bfseries #3}}
    \theoremstyle{TheoremNum}
   
\newtheorem{rec_thm}{Theorem}

\newtheorem{rec_cor}[rec_thm]{Corollary}
\newtheorem{claim*}[rec_thm]{Claim}

\begin{document}

\title[Boundaries of data driven random walks]{Boundaries of data driven random walks on discrete ergodic groupoids}

\author[A. Savini]{A. Savini}
\address{Department of Mathematics, University of Milano-Bicocca, Milan, Italy}
\email{alessio.savini@unimib.it}

\date{\today.\ \copyright{\ A. Savini}.}

\maketitle

\begin{abstract}
Let $(\mathcal{G},\nu)$ be a discrete ergodic groupoid and let $(X,m)$ be a standard probability space equipped with a measure-preserving $\mathbb{Z}$-action generated by an automorphism $T:X \rightarrow X$. Following Bader and Furman \cite{BF:apafi}, under a suitable asymptotic independence condition, in short (APF), we prove that the spaces of ergodic components with respect to the time shift of the past and future random walks on $(\mathcal{G},\nu)$ driven by $(X,m)$ form a boundary pair for $(\mathcal{G},\nu)$. We deduce that any measurable, Zariski dense representation $\rho:\mathcal{G} \rightarrow H$ into a semisimple connected Lie group with trivial center and no compact factors admits two transverse boundary maps. As a consequence, given a compatible map $f:X \rightarrow \mathcal{G}$, if (APF) holds and the composition $F=\rho \circ f$ is integrable, then it must have a simple Lyapunov spectrum.
\end{abstract}

\section{Introduction}

Roughly speaking, a \emph{boundary} of a locally compact second countable group $\Gamma$ can be thought of as a space $B$ that encodes certain analytical or dynamical properties at infinity of $\Gamma$, allowing for a compactification of the group itself. The role of boundaries has become crucial in several areas of Mathematics: two striking examples of their impact are Mostow Rigidity \cite{Most73} and Margulis-Zimmer Superrigidity \cite{margulis:super,zimmer:annals}.

There exist several definitions of boundary in the literature. Bader and Furman \cite{BF14} introduced the concept of \emph{boundary pair}, defined as a pair $B_\pm$ of amenable $\Gamma$-spaces such that the projections onto the factors of the product $B_+ \times B_-$ are \emph{relatively isometrically ergodic}, that is ergodic with respect to suitable fiberwise isometric actions. In the particular case where $B:=B_+=B_-$, we call $B$ a $\Gamma$-\emph{boundary}. 

A similar construction can be extended to the framework of groupoids. A \emph{groupoid} is a small category where all the morphisms are invertible. Prominent examples beyond groups include group actions and equivalence relations. In this context, we will focus exclusively on \emph{measured} groupoids, that is we are going to assume the existence of a probability measure compatible with the groupoid operations. A measured groupoid $(\mathcal{G},\nu)$ is said to be \emph{discrete} if the fiber of the source map onto the \emph{unit space} (\emph{i.e.} the space of objects) is countable. Analogously to the group case, any measured groupoid $(\mathcal{G},\nu)$ admits well-defined notions of \emph{Lebesgue $\mathcal{G}$-space} and \emph{amenable $\mathcal{G}$-space} (Definition \ref{def:groupoid:amenable}). The groupoid itself is \emph{amenable} if its natural action on the unit space is amenable and it is \emph{ergodic} if every invariant subset of units has either full or null measure. 

In a joint work with Sarti \cite{sarti:savini:boundaries}, we extended the Bader-Furman construction by defining a \emph{boundary pair} for $(\mathcal{G},\nu)$ as two amenable $\mathcal{G}$-spaces $\mathcal{B}_\pm$ such that the projections onto the factors of the fiber product $\mathcal{B}_+ \ast \mathcal{B}_-$ over the unit space are relatively isometrically ergodic. Following Bader and Furman \cite{BF:apafi}, in this manuscript we generalize the notion of boundary pair to that of \emph{boundary system} by replacing the fiber product $\mathcal{B}_+ \ast \mathcal{B}_-$ with any amenable $\mathcal{G}$-space which dominates $\mathcal{B}_+ \ast \mathcal{B}_-$ as a measure space and projects onto $\mathcal{B}_\pm$ via relatively isometrically ergodic maps (Definition \ref{def:boundary:system}). 

A major challenge in this setting is to exhibit explicit models for both boundary systems and boundary pairs. For a semidirect groupoid associated with the measure preserving action of a locally compact second countable group $\Gamma$ on a probability space $(X,m)$, a boundary pair is simply given by the product of a boundary pair $B_\pm$ for $\Gamma$ with $X$, namely $B_\pm \times X$ (Example \ref{es:semidirect:boundary}). For an ergodic groupoid $(\mathcal{G},\nu)$, given a measure $\pi$ equivalent to $\nu$ that projects to the same measure on the unit space via both the source and the target maps, we proved \cite[Theorem 2]{sarti:savini:boundaries} that the Poisson boundaries $\mathcal{B}_\pm$ associated with the invariant Markov process generated by $\pi$ form a boundary pair for $(\mathcal{G},\nu)$ (Example \ref{es:poisson:boundary}). 

In this manuscript we will focus our attention on the case of random walks on a discrete ergodic groupoid $(\mathcal{G},\nu)$ driven by a standard probability space $(X,m)$ equipped with a measure preserving $\mathbb{Z}$-action. A measurable map $\theta:X \rightarrow \mathcal{G}$ \emph{compatible} with the groupoid structure naturally defines a measurable representation $\sigma:\mathbb{Z} \ltimes X \rightarrow \mathcal{G}$ which allows the construction of the space $(\Omega,\nu_\Omega)$ of random walks on $(\mathcal{G},\nu)$ driven by $(X,m)$. We denote by $(E,\eta)$ the space of ergodic components of $(\Omega,\nu_\Omega)$ with respect to the bilateral time shift (Definition \ref{def:data:driven:boundary}). In a similar way, we can construct the spaces $(E_\pm,\eta_\pm)$ of ergodic components with respect to the unilateral time shift of the spaces $(\Omega_\pm,\nu_\pm)$ of the future/past random walks on $(\mathcal{G},\nu)$ driven by $(X,m)$, respectively (Definition \ref{future:past:boundary}).  

We will say that the \emph{asymptotic past and future independence condition}, or (APF), is satisfied if $\nu_\Omega$ is projected to the same measure class of the fiber product measure $\eta_+ \ast \eta_-$ (Definition \ref{future:past:condition}). A fundamental example of this property occurs when we choose as $(X,m)$ the space of bilateral trajectories on $(\mathcal{G},\nu)$, namely an infinite sequence of composable elements. In this setting the map $\theta:X \rightarrow \mathcal{G}$ boils down to the projection $\theta((\omega_i)_{i \in \mathbb{Z}})=\omega_0$ and the representation $\sigma$ becomes standard multiplication of $n$ elements in a fixed trajectory. If we fix a suitable initial distribution $\pi$, the boundaries $(E_\pm,\eta_\pm)$ are precisely the Poisson boundaries associated with the invariant Markov process generated by $\pi$. 

The first main result is the following: 

\begin{intro_thm}\label{intro_thm:boundary:system}
Let $(E,\eta)$ be the boundary of random walks on a discrete ergodic groupoid $(\mathcal{G},\nu)$ driven by a standard probability space $(X,m)$. Let $(E_\pm,\eta_\pm)$ be the future and past boundaries with projections $\pi_\pm:E \rightarrow E_\pm$, respectively. Suppose that the condition \textup{(APF)} is satisfied. Then $(E,E_\pm,\pi_\pm)$ is a boundary system for $(\mathcal{G},\nu)$. As a consequence, $E_\pm$ form a boundary pair for $(\mathcal{G},\nu)$.
\end{intro_thm}

For a given standard Borel $\mathcal{G}$-space $V$, the proof of Theorem \ref{intro_thm:boundary:system} relies on the existence of a bijection between $\mathcal{G}$-equivariant functions from $E$ (respectively, $E_\pm$) to $V$ and $\theta$-equivariant functions from $X$ (respectively, $X_\pm$) to $V$ (Theorem \ref{teor:correspondence:EX}). Under this identification, relative isometric ergodicity is deduced from the corresponding property on the projections $X \rightarrow X_\pm$ (Proposition \ref{prop:natural:ext}). Amenability is then obtained by exploiting its characterization via invariant sections of dual measurable $\mathcal{G}$-bundles of Banach spaces. 

A direct application of \cite[Theorem 2]{sarti:savini:functorial} to Theorem \ref{intro_thm:boundary:system} yields the following:

\begin{intro_cor}\label{intro_cor:bounded:cohomology}
Let $(E_\pm,\eta_\pm)$ be the future and past boundaries of random walks on a discrete ergodic groupoid $(\mathcal{G},\nu)$ driven by a standard probability space $(X,m)$. Suppose that condition \textup{(APF)} is satisfied. Then the resolution of essentially bounded $\mathcal{G}$-invariant functions on either $E_+$ or $E_-$ computes the bounded cohomology of $\mathcal{G}$, namely we have that 
$$
\mathrm{H}^k\left(\mathrm{L}^\infty \left(E_+^{(\bullet+1)},\mathbb{R}\right)^\mathcal{G}\right) \cong \mathrm{H}^k\left(\mathrm{L}^\infty \left(E_-^{(\bullet+1)},\mathbb{R}\right)^\mathcal{G}\right) \cong \mathrm{H}^k_{mb}(\mathcal{G},\mathbb{R}).
$$
\end{intro_cor}

Now, let us fix a connected semisimple Lie group $H$ with trivial center and no compact factors. Since $H$ corresponds to the connected component of the real points of an algebraic group, the notion of \emph{Zariski density} for a measurable representation $\rho:\mathcal{G} \rightarrow H$ is well-defined thanks to \cite[Section 5.2]{sarti:savini:boundaries}. Since $(E_\pm,\eta_\pm)$ is a boundary pair for $(\mathcal{G},\nu)$, we can apply \cite[Theorem 4]{sarti:savini:boundaries} to get the following statement: 

\begin{intro_cor}\label{intro_cor:boundary:maps}
Let $(E_\pm,\eta_\pm)$ be the future and past boundaries of random walks on a discrete ergodic groupoid $(\mathcal{G},\nu)$ driven by a standard probability space $(X,m)$. Suppose that condition \textup{(APF)} is satisfied. Given a measurable Zariski dense representation $\rho:\mathcal{G} \rightarrow H$ into a semisimple real Lie group with trivial center and no compact factors, there exist two boundary maps $\psi_\pm:E_\pm \rightarrow H/P$, where $P<H$ is a minimal parabolic subgroup. Additionally, those maps are transverse. 
\end{intro_cor}

For a definition of transverse maps see Section \ref{sec:boundaries}. 

By fixing a finite kernel continuous representation $H \rightarrow \mathrm{GL}(V)$ on an Euclidean space $V$, we can exploit the operator norm $\|  \cdot  \|$ to introduce the pseudo-length function 
$$
| \ \cdot \ |:H \rightarrow [0,\infty), \ \ \ |h|:=\log \max(\lVert h \rVert, \lVert h^{-1}\rVert).
$$ 
In this setting, we say that a measurable representation $\rho:\mathcal{G} \rightarrow H$ is $\theta$-\emph{integrable} if the function $F=\rho \circ \theta$ satisfies
$$
\int_X |F(x)|dm(x)< \infty. 
$$
This notion is well-defined by \cite[Lemma 5.13]{BF:apafi}. 

If $\mathfrak{h}$ is the Lie algebra of $H$ and $\mathfrak{a} \subset \mathfrak{h}$ is a maximal split abelian subalgebra, we denote by $\kappa:H \rightarrow \mathfrak{a}^+$ the Cartan projection onto a fixed positive Weyl chamber $\mathfrak{a}^+$ in $\mathfrak{a}$. By Kingman' Subadditive Ergodic Theorem \cite[Theorem 5.17]{BF:apafi} for almost every $x \in X$, we have the following convergence
$$
\Lambda_F:=\lim_{n \to \infty} \frac{\kappa(F_n(x))}{n} \in \mathfrak{a}^+.
$$
Here $F_n(x)=F(n,x)$ is the cocycle $\mathbb{Z} \ltimes X \rightarrow H$ generated by $F$. 

We call $\Lambda_F$ the \emph{Lyapunov spectrum} of $F$ and we say that it is \emph{simple} if $\Lambda_F$ is in the interior $\mathfrak{a}^{++}$ of $\mathfrak{a}^+$. 

\begin{intro_thm}\label{intro_thm:lyapunov}
Let $(X,m)$ be a standard probability $\mathbb{Z}$-space and let $(\mathcal{G},\nu)$ be a discrete ergodic groupoid. Consider a compatible measurable map $\theta:X \rightarrow \mathcal{G}$ and a measurable Zariski dense representation $\rho:\mathcal{G} \rightarrow H$ into a connected semisimple Lie group with trivial center and no compact factors. Suppose that $\rho$ is $\theta$-integrable and condition \textup{(APF)} is satisfied. Define $F:=\rho \circ \theta$. Then the Lyapunov spectrum of $F$ is simple. 
\end{intro_thm}

The proof of Theorem \ref{intro_thm:lyapunov} follows the argument of \cite[Theorem A]{BF:apafi}, and relies on Corollary \ref{intro_cor:boundary:maps} and on the correspondence established in Theorem \ref{teor:correspondence:EX}. Combined with a detailed study of groupoid actions on compact convex spaces, this allows us to investigate a suitable \emph{contractive property} upon restriction to an induced system on a subset of positive measure. On this induced system, the Lyapunov spectrum coincides with the associated \emph{barycenter}, which lies in $\mathfrak{a}^{++}$, whence the statement. 

Results similar to Theorem \ref{intro_thm:lyapunov} for the group case were obtained by Guivarc'h and Raugi \cite{GRaugi1,GRaugi2}. More precisely, they developed a sufficient condition for simplicity of the Lyapunov spectrum based on the contracting property of the semigroup generated by the support of the initial distribution. This property holds, for instance, when the support generates a Zariski dense semigroup of $H$, as shown by Gol'dsheid and Margulis \cite{GMargulis}. More recently, Bader and Furman \cite{BF:apafi} extended the simplicity of the spectrum to all integrable Zariski dense representations of locally compact second countable groups (still assuming (APF)). It is worth mentioning the works by Bonatti and Viana \cite{BViana} and by Avila and Viana \cite{Aviana} about the simplicity of the Lyapunov spectrum for certain dynamical systems where hyperbolicity occurs. 

When we choose as $(X,m)$ the space of trajectories from Example \ref{es:fundamental:example} (endowed with the bilateral time shift and the usual compatible map), we simply say that $\rho$ is \emph{integrable}. In this context we obtain the following:

\begin{intro_cor}\label{intro_cor:standard:spectrum}
Let $(\mathcal{G},\nu)$ be a discrete ergodic groupoid. Let $\rho:\mathcal{G} \rightarrow H$ be an integrable Zariski dense representation into a connected semisimple Lie group with trivial center and no compact factors. The Lyapunov spectrum associated to $\rho$ is simple. 
\end{intro_cor}

Another relevant case is given by skew-products. More precisely we can consider a standard probability space $(X,m)$ with a measure preserving $\mathbb{Z}$-action generated by $T$. Given a measurable map $f:X \rightarrow \Gamma$ with values in a countable discrete group and a measure preserving ergodic action of $\Gamma$ on a standard probability space $(Z,\zeta)$, we can build a new measure preserving $\mathbb{Z}$-action on the space $(X \times Z,m \otimes \zeta)$ generated by $T_f(x,z):=(Tx,f(x)z)$. We call the dynamical system $(X \times Z, m \otimes \zeta,T_f)$ the \emph{skew-product}. If $\lambda$ is a probability measure equivalent to the counting measure on $\Gamma$, we can form the semidirect groupoid $(\mathcal{G},\nu)=(\Gamma \ltimes Z, \lambda \otimes \zeta)$. The map $f$ naturally induces a compatible map $\theta:X \times Z \rightarrow \mathcal{G}, \ (x,z) \mapsto (f(x),z)$. In this context, we see that if condition (APF) holds in the case of the group $\Gamma$ and the map $f$, then the same holds for the groupoid $\mathcal{G}$ and the map $\theta$ (see Example \ref{es:skew:product}).

\begin{intro_cor}\label{intro_cor:skew:product}
Let $(X,m)$ be a standard probability space with a measure preserving $\mathbb{Z}$-action. Given a discrete countable group $\Gamma$, consider a measurable map $f:X \rightarrow \Gamma$. Assume that condition \textup{(APF)} is satisfied for the group $\Gamma$ and the map $f$. Given a standard probability space $(Z,\zeta)$ with a measure preserving ergodic $\Gamma$-action, let $(X \times Z,m \otimes \zeta,T_f)$ be the skew-product. Denote by $\theta:X \times Z \rightarrow \Gamma \ltimes Z$ the compatible map induced by $f$ into the semidirect groupoid $\Gamma \ltimes Z$. Let $\rho:\Gamma \ltimes Z \rightarrow H$ be a $\theta$-integrable Zariski dense representation into a connected semisimple Lie group with trivial center and no compact factors. If we set $F:=\rho \circ \theta$, then the Lyapunov spectrum of $F$ is simple. 
\end{intro_cor}

The previous statement should be compared with the results obtained by Bader and Furman \cite[Theorem 5.3, Corollary 5.4]{BF14}.

\subsection*{Plan of the paper} In the Section \ref{sec:preliminary} we collect the preliminary notions we need throughout the paper. We first recall measured groupoids and their actions on Lebesgue spaces (Section \ref{sec:groupoids}), followed by the characterization of amenable spaces via invariant sections of measurable bundles of Banach spaces (Section \ref{sec:mes:bundles}). We then discuss algebraic representability (Section \ref{sec:alg:rep})  which allows us to introduce boundary systems and to prove the existence of boundary maps (Section \ref{sec:boundaries}). We conclude the section by recalling the notion of equivariant quotients and extensions (Section \ref{sec:factors:ext}). 

In Section \ref{sec:data:driven:walks} we introduce the boundaries associated with the space of random walks on a discrete ergodic groupoid driven by a fixed probability space. In Section \ref{sec:correspondence:EX} we establish the correspondence theorem and we show that those boundaries form a boundary system. 

Finally, in Section \ref{sec:compact:convex:spaces} we carry out a detailed analysis of measurable actions of discrete ergodic groupoids on compact convex spaces. This analysis will be exploited in the proof of Theorem \ref{intro_thm:lyapunov} (Section \ref{sec:simplicity}).

\subsection*{AI disclosure} The author used ChatGPT Astra 6.3 to better understand the idea behind the proofs by Bader and Furman \cite{BF:apafi}. Additionally, he exploited the same AI tool to edit the exposition and to verify proofs. All the mathematical ideas were developed without the assistance of any AI tool (except for Example \ref{es:simple:skew}). The author takes full responsibility for the results. 

\section{Preliminary definitions}\label{sec:preliminary}

\subsection{Measured groupoids}\label{sec:groupoids} A \emph{groupoid} $\mathcal{G}$ is a small category where all the morphisms are invertible. Let $\mathcal{G}^{(0)}$ be the set of objects, usually called \emph{units}. With a slight abuse of notation, we still denote by $\mathcal{G}$ the set of morphisms and by $\mathcal{G}^{(2)} \subset \mathcal{G} \times \mathcal{G}$ the set of \emph{composable morphisms}. The \emph{source} and the \emph{target} maps will be denoted by $s:\mathcal{G} \rightarrow \mathcal{G}^{(0)}$ and $t:\mathcal{G} \rightarrow \mathcal{G}^{(0)}$, respectively. For a given unit $a \in \mathcal{G}^{(0)}$, we write $\mathcal{G}_a:=s^{-1}(a)$ and $\mathcal{G}^a:=t^{-1}(a)$. Notice that we have a natural embedding of the units in $\mathcal{G}$ given by the map $a \mapsto \mathrm{id}_a$, which allows us to write $s(g)=g^{-1}g$ and $t(g)=gg^{-1}$.

Let $U \subset \mathcal{G}^{(0)}$ be a subset of units. We say that $U$ is \emph{invariant} if, for every $g \in \mathcal{G}$, we have that $s(g) \in U$ if and only if $t(g) \in U$. The \emph{saturation} of $U$ is the subset 
$$
\mathcal{G}U:=\{ t(g) \ | s(g) \in U \}. 
$$
A groupoid $\mathcal{G}$ is \emph{Borel} if $\mathcal{G}$ is a standard Borel space and both the inverse map and the composition are Borel. A \emph{Borel system} of measures for the source map is a family of measures $\{\nu_a\}_{a \in \mathcal{G}^{(0)}}$ such that $\nu_a(\mathcal{G} \setminus \mathcal{G}_a)=0$ and the map 
$$
a \mapsto \nu_a(f):=\int_{\mathcal{G}} f(g)d\nu_a(g),
$$
is Borel for every non-negative bounded Borel function $f:\mathcal{G} \rightarrow \mathbb{R}$. The family $\{\nu_a\}_{a \in \mathcal{G}^{(0)}}$ is a \emph{Haar system} if additionally we have that
$$
g_\ast \nu_{t(g)}=\nu_{s(g)},
$$
for every $g \in \mathcal{G}$. Here $g_\ast$ refers to the pushforward with respect to the right multiplication by $g$. If the fibers of the source map are countable, we say that the groupoid $\mathcal{G}$ is \emph{discrete} and we adopt as Haar system the counting measure on each fiber. 

Let $\mu$ be a probability measure on $\mathcal{G}^{(0)}$. Given a Haar system $\{\nu_a\}_{a \in \mathcal{G}^{(0)}}$, we can define a measure on $\mathcal{G}$ via the following formula:
for a Borel subset $E \subset \mathcal{G}$ we set
$$
\nu(E):=\int_{\mathcal{G}^{(0)}} \nu_a(E)d\mu(a). 
$$
We say that $\mu$ is \emph{invariant} if the inverse map on $\mathcal{G}$ fixes $\nu$. In a similar way, we say that $\mu$ is \emph{quasi-invariant} if the measure class of $\nu$ is fixed by the inverse map. When $\mu$ is quasi-invariant the pair $(\mathcal{G},\nu)$ is called a \emph{measured groupoid}. A measured groupoid is \emph{ergodic} if any invariant subset $U \subset \mathcal{G}^{(0)}$ has either full or null $\mu$-measure.

\begin{es}[Semidirect groupoids]\label{es:semidirect:groupoid}
Let $\Gamma$ be a countable group acting in a measure preserving way on a standard probability space $(X,m)$. The product $\mathcal{G}:=\Gamma \times X$ can be turned into a measured groupoid. The composable elements are
$$
\mathcal{G}^{(2)}:=\{((\gamma_1,x_1),(\gamma_2,x_2)) \in \mathcal{G}^2 \ | \ x_1=\gamma_2x_2 \},
$$
and the groupoid laws are given by
$$
(\gamma_1,\gamma_2x)(\gamma_2,x):=(\gamma_1\gamma_2,x), \ \ (\gamma,x)^{-1}:=(\gamma^{-1},\gamma x). 
$$
In this case, the unit space is identified with $X$. The source is given by the projection on $X$, namely $s(\gamma,x)=x$, whereas the target is given by the action function $t(\gamma,x)=\gamma x$.

If we denote by $m_\Gamma$ the counting measure, by setting $\nu=m_\Gamma \otimes m$ we obtain that $(\mathcal{G},\nu)$ is a measured groupoid. Additionally, it is ergodic if and only if the $\Gamma$-action is ergodic. We call $(\mathcal{G},\nu)$ a \emph{semidirect groupoid} or \emph{action groupoid}. We will denote it by $\Gamma \ltimes X$. 
\end{es}

\begin{es}[Measured equivalence relations]\label{es:equivalence:relation}
Let $(X,m)$ be a standard probability space and let $\mathcal{R}\subseteq X \times X$ be a Borel equivalence relation whose classes are countable. There exists a natural groupoid structure on $\mathcal{R}$. The composable elements are given by 
$$
\mathcal{R}^{(2)}:=\{((x,y),(z,w)) \in \mathcal{R}^2 \ | \ y=z \},
$$
and the groupoid operations are defined as
$$
(x,y)(y,z)=(x,z), \ \ \ (x,y)^{-1}=(y,x).
$$
In this context, the unit space is given by the diagonal and it is identified with $X$. Both the target and the source boil down to the projections on the first factor and on the second one, respectively. 

Since the equivalence classes are countable, we can naturally define a measure on $\mathcal{R}$: for every Borel subset $E \subseteq \mathcal{R}$ we define
$$
\nu(E)=\int_X |y\in X:(y,x)\in E|dm(x).
$$

Assume moreover that $\mathcal R$ is \emph{measure-preserving}, namely that every partial Borel isomorphism $\varphi:A\to B$, whose graph is contained in $\mathcal{R}$, preserves the measure $m$. Then the measure $\nu$ is invariant under the inverse map. Consequently, $(\mathcal{R},\nu)$ is a measured groupoid in the sense introduced above. Furthermore, it is ergodic if and only if $\mathcal{R}$ is ergodic, namely every $\mathcal{R}$-invariant Borel subset of $X$ has either zero or full measure. We say that $(\mathcal{R},\nu)$ is a \emph{measured equivalence relation}.
\end{es}

Let $(\mathcal{G},\nu)$ be a measured groupoid, with $s_\ast(\nu) \sim \mu$, where $\mu$ is the quasi-invariant measure on $\mathcal{G}^{(0)}$ and $\sim$ refers to the fact that they are in the same measure class. Given a Borel space $V$, an \emph{anchor map} for $V$ is a measurable map $r:V \rightarrow \mathcal{G}^{(0)}$. The \emph{fiber product} of $\mathcal{G}$ and $V$  is given by 
$$
\mathcal{G}{}_s \ast_r V:=\{ (g,v) \in \mathcal{G} \times V \ | \ s(g)=r(v)\},
$$
where the product is taken with respect to $s$ and $r$. We say that $V$ is a Borel $\mathcal{G}$-\emph{space} if there exists an action map
$$
\cdot : \mathcal{G}{}_s \ast_r V \rightarrow V, \ \ (g,v) \mapsto gv
$$
which is Borel and such that:
\begin{enumerate}
\item $r(gv)=t(g)$, whenever the action makes sense;
\item $\mathrm{id}_a v=v$, for every $a \in \mathcal{G}^{(0)}$ and every $v \in r^{-1}(a)$;
\item $g(hv)=(gh)v$, whenever both the composition and the action make sense. 
\end{enumerate}

Given a Borel $\mathcal{G}$-space $V$, the fiber product $\mathcal{H}:=\mathcal{G}{}_s \ast_r V$ admits a natural structure of Borel groupoid with composable elements and groupoid laws completely analogous to the ones of Example \ref{es:semidirect:groupoid}. Additionally, if on $V$ we consider a measure $n$ such that $r_\ast(n) \sim \mu$, we can define a measure on $\mathcal{H}$ as follows
$$
(\nu \ast n)(f):=\int_{V} \int_{\mathcal{G}} f(g,v)d\nu_{r(v)}(g)dn(v),
$$
for every bounded non-negative Borel function $f:\mathcal{H} \rightarrow \mathbb{R}$. We say that $n$ is \emph{invariant} if $\nu \ast n$ is fixed by the inverse map on $\mathcal{H}$, namely $(g,v) \mapsto (g^{-1},gv)$. In a similar way, we say that it is \emph{quasi-invariant} if the measure class of $\nu \ast n$ is fixed by the inverse map. 

\begin{defn}[Lebesgue $\mathcal{G}$-space]\label{def:lebesgue:g:space}
Let $(\mathcal{G},\nu)$ be a measured groupoid and let $V$ be a Borel $\mathcal{G}$-space with a quasi-invariant measure $n$. We call the measure space $(V,n)$ a \emph{Lebesgue $\mathcal{G}$-space}. The measured groupoid $(\mathcal{G} \ast V, \nu \ast n)$ is called the \emph{semidirect groupoid} or \emph{action groupoid} associated with the Lebesgue space. We will denote it by $\mathcal{G} \ltimes V$. We say that $(V,n)$ is \emph{ergodic} if the action groupoid $\mathcal{G} \ltimes V$ is ergodic. 
\end{defn}

\subsection{Measurable bundles and amenability}\label{sec:mes:bundles} Given a measured groupoid $(\mathcal{G},\nu)$ and a Lebesgue $\mathcal{G}$-space $(V,n)$, let $\mathcal{F}=\{F_v\}_{v \in V}$ be a collection of Banach spaces. A \emph{section} for $\mathcal{F}$ is simply a map
$$
\sigma:V \rightarrow \bigcup_{v \in V} F_v, \ \ \sigma(v) \in F_v, \ \ \forall v \in V.
$$
A \emph{measurable structure} on $\mathcal{F}$ is a family $\mathcal{M}$ of sections which satisfies the following properties:
\begin{enumerate}
\item if $\sigma_1,\sigma_2 \in \mathcal{M}$, then $\sigma_1 + \sigma_2 \in \mathcal{M}$ and $\varphi \cdot \sigma_1 \in \mathcal{M}$, where $\varphi:V \rightarrow \mathbb{R}$ is any $n$-measurable function;
\item if $\sigma \in \mathcal{M}$, then $v \mapsto \lVert \sigma(v) \rVert_{F_v}$ is $n$-measurable;
\item given a sequence $(\sigma_k)_{k \in \mathbb{N}}$ of elements in $\mathcal{M}$, if $\sigma_k \to \sigma$ almost $n$-everywhere, then $\sigma \in \mathcal{M}$. 
\end{enumerate}
We say that the pair $(\mathcal{F},\mathcal{M})$ is a \emph{measurable bundle of Banach spaces} over $(V,n)$ with \emph{measurable sections} $\mathcal{M}$. The measurable bundle is \emph{separable} if there exists a countable family of sections $\{\sigma_\ell\}_{\ell \in \mathbb{N}}$ such that $\{\sigma_\ell(v)\}_{\ell \in \mathbb{N}}$ is dense in $F_v$, for almost $n$-every $v \in V$. 
Since the intersection of measurable structures is still a measurable structure, it is well-defined the smallest measurable structure \emph{generated} by a linear subspace $\mathcal{N}$ of sections with measurable norm. 

\begin{es}[Pullback of a measurable bundle]\label{es:pullback:bundle}
Let $\pi:(U,m) \rightarrow (V,n)$ be a Borel map between Lebesgue $\mathcal{G}$-spaces, such that $\pi_\ast m \ll n$. Given a measurable bundle $\mathcal{F}=\{F_v\}_{v \in V}$ over $V$ with measurable sections $\mathcal{M}$, we can define the \emph{pullback bundle} $\mathcal{L}:=\{L_u\}_{u \in U}$ over $U$ as follows: we consider the family of Banach spaces given by
$$
L_u:=F_{\pi(u)}, \ \ \forall u \in U, 
$$
with measurable structure $\pi^\ast \mathcal{M}$ generated by the sections $\mathcal{N}:=\{ \sigma \circ \pi \ | \ \sigma \in \mathcal{M}\}$. We refer to the book by Anantharaman-Delaroche and Renault \cite[Appendix A.3]{delaroche:renault:libro} for more details. We will write $\mathcal{L}:=\pi^\ast \mathcal{F}$. 
\end{es}

\begin{es}[Dual measurable bundle]\label{es:dual:bundle}
Let $(\mathcal{F},\mathcal{M})$ be a separable measurable bundle over a Lebesgue $\mathcal{G}$-space $(V,n)$. We can endow the collection $\mathcal{F}^\ast:=\{F_v^\ast\}_{v \in V}$ with a measurable structure as follows: we define
$$
\mathcal{M}^\ast:=\{ \psi \ \textup{section of} \ \mathcal{F}^\ast \ | \ v \mapsto \langle \psi(v),\sigma(v) \rangle \ \textup{is $n$-measurable}, \ \forall \sigma \in \mathcal{M} \}. 
$$
By the separability assumption, the pair $(\mathcal{F}^\ast,\mathcal{M}^\ast)$ is a measurable bundle \cite[Lemma A.3.7]{delaroche:renault:libro} over $(V,n)$ called the \emph{dual measurable bundle}. 
\end{es}

\begin{defn}[Space of essentially bounded sections]\label{def:essentially:bounded:sections}
Let $(V,n)$ be a Lebesgue $\mathcal{G}$-space, where $(\mathcal{G},\nu)$ is a measured groupoid. If $(\mathcal{F},\mathcal{M})$ is a measurable bundle of Banach spaces and $\sigma \in \mathcal{M}$, we denote by 
$$
\lVert \sigma \rVert:V \rightarrow \mathbb{R}, \ \ \lVert \sigma \rVert(v):=\lVert \sigma(v) \rVert_{F_v}. 
$$
The \emph{space of essentially bounded sections} for $\mathcal{F}$ is given by 
$$
\mathrm{L}^\infty(V,\mathcal{F}):=\{ \sigma \in \mathcal{M} \ | \ \lVert \sigma \rVert \in \mathrm{L}^\infty(V,n) \}/ \sim,
$$
where two sections are equivalent if they coincide $n$-almost everywhere. This is naturally a Banach space with norm $\lVert [\sigma] \rVert_{\mathrm{L}^\infty(V,\mathcal{F})}:=\text{ess\,sup}_{v \in V}\lVert \sigma(v) \rVert_{F_v}$. 
\end{defn}

We conclude the section by recalling the notion of amenability for groupoids. Let $(\mathcal{G},\nu)$ be a measured groupoid and let $\mathcal{F}:=\{F_a\}_{a \in \mathcal{G}^{(0)}}$ be a measurable bundle of Banach spaces over the units. If we denote by $\underline{\mathcal{F}}:=\bigcup_{a \in \mathcal{G}^{(0)}} F_a$ the union of all the fibers, we have a natural anchor map 
$$
r:\underline{\mathcal{F}} \rightarrow \mathcal{G}^{(0)}, \  r(v)=a, \  \forall v \in F_a.
$$
A $\mathcal{G}$-\emph{action} on $\mathcal{F}$ is a map
$$
\cdot \ : \mathcal{G}{}_s\ast_r\underline{\mathcal{F}} \rightarrow \underline{\mathcal{F}}
$$
which satisfies the usual properties. Such an action is \emph{isometric} if we have that:
\begin{enumerate}
\item for any $g \in \mathcal{G}$, the map 
$$
g \cdot \ :F_{s(g)} \rightarrow F_{t(g)}, \ \  v \mapsto g \cdot v,
$$
is an isometry;
\item for any measurable section $\sigma$ of $\mathcal{F}$, the map $g \mapsto g\cdot \sigma(s(g))$ is a measurable section of the bundle $t^\ast \mathcal{F}$ over $\mathcal{G}$. 
\end{enumerate}
In the latter context, we refer to $\mathcal{F}$ as a \emph{measurable $\mathcal{G}$-bundle}. Given a separable measurable $\mathcal{G}$-bundle $(\mathcal{F},\mathcal{M})$ over the space $\mathcal{G}^{(0)}$, a family $a \mapsto C_a \subset B_1(0) \subset F^\ast_a$ of weak-${}^\ast$ compact convex sets in the dual bundle is a \emph{measurable $\mathcal{G}$-field} if there exists a countable set of essentially bounded sections of $\mathcal{F}^\ast$ whose fiberwise closed convex hull is precisely $C_a$ and such that $g\cdot C_{s(g)}=C_{t(g)}$, for almost every $g \in \mathcal{G}$. 

\begin{defn}[Amenable measured groupoid]\label{def:groupoid:amenable}
Let $(\mathcal{G},\nu)$ be a measured groupoid. We say that $\mathcal{G}$ is \emph{amenable} if for every separable $\mathcal{G}$-bundle $\mathcal{F}$ over $\mathcal{G}^{(0)}$ and every measurable $\mathcal{G}$-field $\{C_a\}_{a \in \mathcal{G}^{(0)}}$ of weak-${}^\ast$ compact convex sets of $\mathcal{F}^\ast$, there exists an essentially bounded $\mathcal{G}$-invariant section, namely an element $\sigma \in \mathrm{L}^\infty(\mathcal{G}^{(0)},\mathcal{F}^\ast)$ such that $\sigma(a) \in C_a$, for almost every $a \in \mathcal{G}^{(0)}$, and $g \cdot \sigma(s(g))=\sigma(t(g))$, for almost every $g \in \mathcal{G}$.

A Lebesgue $\mathcal{G}$-space $(V,n)$ is \emph{amenable} if the action groupoid $\mathcal{G} \ltimes V$ is amenable. 
\end{defn}

\subsection{Algebraic representability for ergodic groupoids}\label{sec:alg:rep} 
A \emph{morphism} between groupoids $\mathcal{G},\mathcal{H}$ is simply a functor $f:\mathcal{G} \rightarrow \mathcal{H}$. More precisely, $f:\mathcal{G} \rightarrow \mathcal{H}$ is a function such that, if $(x,y) \in \mathcal{G}^{(2)}$, then $(f(x),f(y)) \in \mathcal{H}^{(2)}$ and it holds that $f(xy)=f(x)f(y)$. If $\mathcal{G},\mathcal{H}$ are Borel groupoids, a morphism $f:\mathcal{G} \rightarrow \mathcal{H}$ is \emph{measurable} if it is a Borel function. Two measurable morphisms $f_0,f_1:\mathcal{G} \rightarrow \mathcal{H}$ are \emph{similar} if there exists a measurable function $h:\mathcal{G}^{(0)} \rightarrow \mathcal{H}$ such that 
\begin{equation}\label{eq:mor:similar}
f_1(x)=h(t(x))f_0(x)h(s(x))^{-1},
\end{equation}
is well-defined and it holds for all $x \in \mathcal{G}$. 

We want now to introduce the notion of algebraic representability for an ergodic groupoid. We refer to \cite{sarti:savini:boundaries} for more details. Let $(\mathcal{G},\nu)$ be an ergodic groupoid. Consider a field $\kappa$ with a non-trivial absolute value which induces a complete and separable topology. Let $\mathbf{H}$ be an algebraic group over $\kappa$, with $\kappa$-points given by $H:=\mathbf{H}(\kappa)$. An \emph{algebraic representation} of a measurable morphism $\rho:\mathcal{G} \rightarrow H$ is the datum of a pair $(\mathbf{V},\varphi_{\mathbf{V}})$, where $\mathbf{V}$ is an algebraic $\kappa$-variety with a $\kappa$-algebraic $\mathbf{H}$-action, and 
$$
\varphi_{\mathbf{V}}:\mathcal{G}^{(0)} \rightarrow \mathbf{V}(\kappa)
$$
is a $\rho$-equivariant measurable map, namely
$$
\varphi_{\mathbf{V}}(t(g))=\rho(g)\varphi_{\mathbf{V}}(s(g)),
$$
for almost every $g \in \mathcal{G}$. We refer to an algebraic representation of $\rho$ via the pair $(\mathbf{V},\varphi_{\mathbf{V}})$. A \emph{morphism} between two algebraic representations $(\mathbf{V},\varphi_{\mathbf{V}})$ and $(\mathbf{U},\varphi_{\mathbf{U}})$ is a $\kappa$-algebraic $\mathbf{H}$-equivariant map $\Theta:\mathbf{V} \rightarrow \mathbf{U}$ such that $\Theta \circ \varphi_{\mathbf{V}}=\varphi_{\mathbf{U}}$. An algebraic representation $(\mathbf{V},\varphi_{\mathbf{V}})$ of $\rho$ is of \emph{coset type} if the variety $\mathbf{V}$ is homogeneous, namely there exists a $\kappa$-algebraic subgroup $\mathbf{L} < \mathbf{H}$ so that $\mathbf{V}=\mathbf{H}/\mathbf{L}$. By \cite[Theorem 5.5]{sarti:savini:boundaries} the category of algebraic representations admits an initial object of coset type. If $(\mathbf{H}/\mathbf{L},\varphi)$ is such an initial object, we call the pair $(\mathbf{L},\varphi)$ the \emph{algebraic gate} associated to $\rho$ and $\mathbf{L}$ is the \emph{algebraic hull} of $\rho$. We say that $\rho$ is \emph{Zariski dense} if the algebraic hull coincides with $\mathbf{H}$. By \cite[Corollary 4.2]{sarti:savini:2026} Zariski density depends only on the similarity class of $\rho$.

\subsection{Boundaries for ergodic groupoids}\label{sec:boundaries} Fix an ergodic groupoid $(\mathcal{G},\nu)$. Let $U$ and $V$ be two standard Borel $\mathcal{G}$-spaces. Given a measurable function $f:U \rightarrow V$, a \emph{metric along $f$} is a Borel function 
$$
d:U{}_f \ast_fU \rightarrow [0,\infty), \ \ 
$$
such that the restriction 
$$
d_v:f^{-1}(v) \times f^{-1}(v) \rightarrow [0,\infty)
$$
gives to $f^{-1}(v)$ a structure of separable metric space, for every $v \in V$. Assume now that $f$ is $\mathcal{G}$-equivariant, namely $f(g \cdot u)=g \cdot f(u)$, for every $u \in U$. We say that $\mathcal{G}$ acts \emph{fiberwise isometrically} along $f$ if it holds that
$$
d_{g\cdot v}(g \cdot u_1,g \cdot u_2)=d_v(u_1,u_2),
$$
for every $g \in \mathcal{G}$,$v \in V$ and every $u_1,u_2 \in f^{-1}(v)$. 

Given two Lebesgue $\mathcal{G}$-spaces $(A,\alpha)$,$(B,\beta)$, we denote by $\mathrm{L}^0(A,B)$ the set of classes of measurable maps between $A$ and $B$ such that  $r_B(f(a))=r_A(a)$ for almost every $a \in A$, where two functions are identified if they coincide almost everywhere. Here $r_A$ and $r_B$ are the anchor maps. A $\mathcal{G}$-\emph{map} is simply a class of $\mathcal{G}$-equivariant measurable functions. With an abuse of notation, we will refer to an element of $\mathrm{L}^0(A,B)$ by fixing a representative of the chosen class. A $\mathcal{G}$-map will be assumed to be measure class preserving. 

A $\mathcal{G}$-equivariant map $p:A \rightarrow B$ is \emph{relatively isometrically ergodic} if for every pair of standard Borel $\mathcal{G}$-spaces $U,V$, every fiberwise isometric $\mathcal{G}$-action along a map $f:U \rightarrow V$, and any commutative diagram of $\mathcal{G}$-maps and $\mathcal{G}$-equivariant Borel maps
\begin{center}
\begin{tikzcd}
  A \arrow[rr, "\Phi"] \arrow[d, "p"] && U \arrow[d, "f"]\\
  B \arrow[rru,dotted,"\varphi'"] \arrow[rr, "\phi"] && V,
  \end{tikzcd}
\end{center}
there exists a $\mathcal{G}$-equivariant lift $\varphi':B  \rightarrow U$. 

\begin{defn}[Boundary system and pairs]\label{def:boundary:system}
Let $(\mathcal{G},\nu)$ be an ergodic groupoid. Let $(B,B_+,B_-)$ be a triple of Lebesgue $\mathcal{G}$-spaces with $\mathcal{G}$-maps $\pi_\pm:B \rightarrow B_\pm$. We say that $(B,B_\pm,\pi_\pm)$ is a \emph{boundary system} for $\mathcal{G}$ if the groupoids $\mathcal{G} \ltimes B, \mathcal{G} \ltimes B_\pm$ are amenable, $\pi_\pm$ are relatively isometrically ergodic and the map 
$$
\Pi:B \rightarrow B_+ \ast B_-, \ \ b \mapsto (\pi_+(b),\pi_-(b))
$$
is measure class preserving. Here the fiber product is taken with respect to the natural anchor maps and $B_+ \ast B_-$ has the fiber product measure class. In this context, $B_\pm$ is a \emph{boundary pair} for $\mathcal{G}$. 
\end{defn}

\begin{oss}
Given a boundary system $(B,B_\pm,\pi_\pm)$ for an ergodic groupoid $(\mathcal{G},\nu)$, we can see that the definition of boundary pair $(B_+,B_-)$ is consistent with \cite[Definition 3.8]{sarti:savini:boundaries}. The fact that the groupoids $\mathcal{G} \ltimes B_\pm$ are amenable is part of Definition \ref{def:boundary:system}. The fact that the projections $\pi_1:B_+ \ast B_- \rightarrow B_+$ and $\pi_2:B_+ \ast B_- \rightarrow B_-$ are relatively isometrically ergodic follows directly from the same properties on the maps $\pi_\pm$, since we have that 
$$\pi_+=\pi_1 \circ \Pi, \ \ \ \pi_-=\pi_2 \circ \Pi.$$ 
Conversely, given a boundary pair $B_\pm$ for $\mathcal{G}$ in the sense of \cite[Definition 3.8]{sarti:savini:boundaries}, the system $(B_+ \ast B_-,B_\pm,\pi_{1/2})$ is a boundary system for $\mathcal{G}$ in the sense of Definition \ref{def:boundary:system}. 
\end{oss}

\begin{es}[Boundary system for semidirect groupoids]\label{es:semidirect:boundary}
Let $\Gamma$ be a discrete countable group acting in a measure preserving way on a standard probability ergodic space $(X,m)$. If $(B,B_\pm,\pi_\pm)$ is a boundary system for the group $\Gamma$ \cite[Definition 2.11]{BF:apafi}, then $(B \times X, B_\pm \times X, \pi_\pm \times \mathrm{id})$ is a boundary system for the action groupoid $\mathcal{G}:=\Gamma \ltimes X$  (for a proof see \cite[Theorem 1]{sarti:savini:boundaries}). 
\end{es}

\begin{es}[Poisson boundaries]\label{es:poisson:boundary}
Let $(\mathcal{G},\nu)$ be an ergodic groupoid with quasi-invariant measure $\mu$ on $\mathcal{G}^{(0)}$. Fix a probability measure $m$ such that $m \sim \nu$ and $s_\ast(m)=t_\ast(m)=\mu$. We define the measure $\check{m}$ via the rule $d\check{m}(g):=dm(g^{-1})$. Both $m$ and $\check{m}$ generate an invariant Markov operator on $\mathcal{G}$ \cite[Section 4]{sarti:savini:boundaries}. The \emph{Poisson boundaries} $(\mathcal{B},\theta_\mu),(\check{\mathcal{B}},\check{\theta}_\mu)$ defined with starting distribution $\mu$ are a boundary pair for $\mathcal{G}$ \cite[Theorem 2]{sarti:savini:boundaries}. As a consequence, $(\mathcal{B} \ast \check{\mathcal{B}},\mathcal{B},\check{\mathcal{B}},\pi,\check{\pi})$ is a boundary system in the sense of Definition \ref{def:boundary:system}. Here $\pi$ and $\check{\pi}$ are the projections.
\end{es}

\begin{thm}{\cite[Theorem 4]{sarti:savini:boundaries}}\label{thm:boundary:maps}
Let $\rho:\mathcal{G} \rightarrow H$ be a measurable Zariski dense representation of an ergodic groupoid $(\mathcal{G},\nu)$ into a semisimple real Lie group with trivial center and no compact factors. Let $B_\pm$ be a boundary pair for $(\mathcal{G},\nu)$. There exist two $\rho$-equivariant measurable maps $\psi_\pm:B_\pm \rightarrow H/P$, where $P$ is a minimal parabolic subgroup.
\end{thm}

Following the proof of \cite[Theorem 4]{sarti:savini:boundaries} one can argue something stronger: if $\mathcal{M}^1(H/P)$ is the set of probability measures on $H/P$, then any $\rho$-equivariant measurable map $B_\pm \rightarrow \mathcal{M}^1(H/P)$ boils down to the composition $\delta \circ \psi_\pm$, where 
$$\delta:H/P \rightarrow \mathcal{M}^1(H/P), \ \ \delta(\xi)=\delta_\xi,$$ is the embedding given by Dirac measures. The claim follows from the fact that the $H$-stabilizer of a probability measure is algebraic \cite[Corollary 3.2.18]{zimmer:libro} and by the existence and uniqueness of initial objects in the category of algebraic representations. We call the maps $\psi_\pm$ of Theorem \ref{thm:boundary:maps} \emph{boundary maps}. 

Another relevant property of boundary maps is the Zariski density of slices. More precisely, let $B_\pm$ be a boundary pair with anchor maps $r_\pm:B_\pm \rightarrow \mathcal{G}^{(0)}$. We denote by $B_\pm^a:=r_\pm^{-1}(a)$. Given a measurable Zariski dense representation $\rho:\mathcal{G} \rightarrow H$ with boundary maps $\psi_\pm:B_\pm \rightarrow H/P$, for $a \in \mathcal{G}^{(0)}$, we denote by
$$
\psi_\pm^a:B_\pm^a \rightarrow H/P,
$$
the $a$-\emph{slice} of $\psi$ (defined by restriction). By \cite[Lemma 5.9]{sarti:savini:boundaries} we know that almost every slice of $\psi_\pm$ is \emph{essentially Zariski dense}. 

We want to show that $\psi_\pm$ are also transverse. Before doing that, we need to introduce some notation. If $P<H$ is a minimal parabolic subgroup, $w_0$ is the longest element in the Weyl group and $Z$ is the $H$-stabilizer of the pair $(P,w_0P)$, there exists a map 
$$
\mathbf{opp}:H/Z \rightarrow H/P \times H/P, \ \ \ gZ \mapsto (gw_0P,gP),
$$
which is an embedding whose image is open and dense. We call two points $\xi_1,\xi_2 \in H/P$ \emph{transverse} if they lie in the image of $\mathbf{opp}$. Given a boundary pair $B_\pm,$ for $(\mathcal{G},\nu)$ and anchor maps $r_\pm:B_\pm \rightarrow \mathcal{G}^{(0)}$, let $B_+ \ast B_-$ be the fiber product with respect to $r_\pm$. Consider two measurable maps $\psi_\pm:B_\pm \rightarrow H/P$. We can define the map 
$$
\Psi:B_+ \ast B_- \rightarrow H/P \times H/P, \ \ \Psi(b_1,b_2):=(\psi_+(b_1),\psi_-(b_2)).
$$
We say that $\psi_\pm$ are \emph{transverse} if the essential image of $\Psi$ lies in the subset of transverse pairs. Equivalently, we require that the pair $(\psi_+(b_1),\psi_-(b_2))$ is transverse, for almost every $(b_1,b_2) \in B_+ \ast B_-$.

\begin{prop}[Boundary maps are transverse]\label{prop:boundary:transverse}
Let $(\mathcal{G},\nu)$ be an ergodic groupoid and consider a measurable Zariski dense representation $\rho:\mathcal{G} \rightarrow H$ into a real semisimple Lie group with trivial center and no compact factors. Given a boundary pair $B_\pm$ and boundary maps $\psi_\pm:B_\pm \rightarrow H/P$, we have that $\psi_+$ and $\psi_-$ are transverse. 
\end{prop}

\begin{proof}
Consider the map 
$$
\Psi:B_+ \ast B_- \rightarrow H/P \times H/P, \ \ (b_1,b_2) \mapsto (\psi_+(b_1),\psi_-(b_2)). 
$$
We need to show that for almost every $(b_1,b_2)$, we have that $\Psi(b_1,b_2) \in \mathrm{Im}(\mathbf{opp})$. We define the set:
$$
\mathfrak{X}:=\{ (b_1,b_2) \in B_+ \ast B_- \ | \ \Psi(b_1,b_2) \in \mathrm{Im}(\mathbf{opp}) \}. 
$$
Since both $\psi_+$ and $\psi_-$ are $\rho$-equivariant, the set $\mathfrak{X}$ is $\mathcal{G}$-invariant. By \cite[Remark 5.8]{sarti:savini:boundaries} the space $B_+ \ast B_-$ is ergodic and hence we have that $\mathfrak{X}$ has either full or null measure. By contradiction, assume that $\mathfrak{X}$ has null measure. Given $b_1 \in B_+$, we denote by 
$$
\mathbf{nt}(b_1):=\{ \xi \in H/P \ | \ \xi \ \textup{is not transverse to} \ \psi_+(b_1)\}. 
$$
The latter is a Zariski closed proper subset of $H/P$. Moreover, for almost every $b_1 \in B_+$, we must have that 
$$
\psi_-(b_2) \in \mathbf{nt}(b_1), 
$$
for almost every $b_2 \in B_-^{r_+(b_1)}$. As a consequence, as $b_1$ varies in $B_+$, the essential image of the $r_+(b_1)$-slice of $\psi_-$ is contained in $\mathbf{nt}(b_1)$. This contradicts the fact that boundary maps have essentially Zariski dense slices and concludes the proof. 
\end{proof} 

\subsection{Equivariant quotients, extensions and ergodic components}\label{sec:factors:ext}
Let $(X,m)$ be a standard probability space with a $\sigma$-algebra $\mathcal{X}$. A measure preserving action of $\mathbb{Z}$ on $X$ is uniquely determined by an invertible transformation $T:X \rightarrow X$, such that $T_\ast m=m$. We will denote such a dynamical system by $(X,\mathcal{X},m,T)$. We will adopt the same notation for a measure preserving action of $\mathbb{N}$ generated by a (not necessarily invertible) transformation $S:X \rightarrow X$.

Consider two dynamical systems $(X,\mathcal{X},m,T)$ and $(Y,\mathcal{Y},n,S)$ as above. We say that a measurable map $p:X \rightarrow Y$ is an \emph{equivariant quotient} if it holds that $p_\ast(m)=n$ and 
$$
p(T(x))=S(p(x)),
$$
for almost $m$-every $x \in X$. By Hahn disintegration \cite[Theorem 2.1]{hahn} we have a \emph{disintegration} of $m$ along $p$, namely a family of measures $\{m_y\}_{y \in Y}$ on $X$ such that 
$m_y(X \setminus p^{-1}(y))=0$ and
$$ 
\int_Xf(x)dm(x)=\int_Y \int_Xf(x)dm_y(x) dn(y),
$$
is well-defined and verified by every bounded Borel function $f:X \rightarrow \mathbb{R}$. For $\mathbb{Z}$-actions, by the uniqueness of the disintegration, the family is also \emph{equivariant}, namely it satisfies $m_{Sy}=T_\ast(m_y)$. With an equivalent formulation, we will refer to $Y$ as a \emph{factor} of $X$. 

Consider now $\mathcal{B} \subset \mathcal{X}$ a $m$-complete sub-$\sigma$-algebra of $\mathcal{X}$. It is well-known that, up to isomorphism, there exists a unique Lebesgue space $(Y,\mathcal{Y},n)$ and a measurable map $p:X \rightarrow Y$ such that $p^{-1}(\mathcal{Y})=\mathcal{B}$. Here $p^{-1}(\mathcal{Y})$ is the $\sigma$-algebra containing the sets of the form $p^{-1}(E)$, with $E \in \mathcal{Y}$. 

If we fix a measure preserving transformation $T:X \rightarrow X$, we can consider the sub-$\sigma$-algebra 
$$
T^{-1}\mathcal{B}:=\{ T^{-1}(E) \ | \ E \in \mathcal{B} \}. 
$$
We say that $\mathcal{B}$ is $T$-\emph{invariant} if $T^{-1}\mathcal{B} \subset \mathcal{B}$. Given a $T$-invariant $m$-complete sub-$\sigma$-algebra $\mathcal{B} \subset \mathcal{X}$, the factor $(Y,\mathcal{Y},n)$ comes with an additional measure preserving transformation $S:Y \rightarrow Y$ such that the quotient projection is equivariant. When $T$ is invertible, it is worth noticing that the map $S$ is invertible if and only if $T^{-1}\mathcal{B}=\mathcal{B}$. 

We now want to reverse the construction. Consider a dynamical system $(Y,\mathcal{Y},n,S)$, where $S$ is not necessarily invertible. We can construct a sequence of spaces $\{Y_n:=Y\}_{n \in \mathbb{N}}$ and a sequence of maps
\begin{center}
\begin{tikzcd}
 \ldots \arrow[r, "S"]& Y_2 \arrow[r, "S"] & Y_1 \arrow[r,"S"] & Y_0.
  \end{tikzcd}
\end{center}
We define the inverse limit $(X,\mathcal{X},m,T)=\varprojlim_{n \in \mathbb{N}} Y_n$ and we set $p:X \rightarrow Y=Y_0$. In a similar way, the inverse limit of the maps $S$ defines an invertible transformation $T:X \rightarrow X$. More precisely, we have that
$$
X=\{ (y_n)_{n \in \mathbb{N}} \in Y^{\mathbb{N}} \ | \ \ S(y_{n+1})=y_n \ \textup{for all $n \geq 0$} \},
$$
with invertible transformation $T(y_0,y_1,\ldots)=(S(y_0),y_0,y_1,\ldots)$. The projection $p$ is naturally equivariant with respect to $T$ and $S$, realizing $Y$ as a factor of $X$. We call $(X,\mathcal{X},m,T)$ the \emph{invertible extension} of $(Y,\mathcal{Y},n,S)$. 

\begin{prop}{\cite[Proposition 2.15]{BF:apafi}}\label{prop:natural:ext}
Consider a dynamical system $(Y,\mathcal{Y},n,S)$, where $S$ is not necessarily invertible. Let $(X,\mathcal{X},m,T)$ be the natural invertible extension. The projection $p:X \rightarrow Y$ is relatively isometrically ergodic with respect to the action of $\mathbb{N}$. 
\end{prop}

We conclude by recalling how to construct the space of ergodic components. Let $(X,\mathcal{X},m,T)$ be a dynamical system, where $T$ is not necessarily invertible. We can consider the sub-$\sigma$-algebra of $T$-invariant subsets, namely
$$
\mathcal{X}^T:=\{ E \in \mathcal{X} \ | \  T^{-1}(E)=E\}. 
$$
By what we have seen so far, starting from $\mathcal{X}^T$, we can construct a factor $(Y,\mathcal{Y},n)$ with projection $p:X \rightarrow Y$. We call $Y$ the \emph{space of ergodic components} with respect to $T$ and we denote it by $Y=X \sslash T$. 

\section{Data driven random walks and boundaries}

\subsection{Data driven random walks on groupoids}\label{sec:data:driven:walks}

Let $(X,m)$ be a standard probability space with a probability measure preserving $\mathbb{Z}$-action generated by an automorphism $T:X \rightarrow X$. Consider an ergodic groupoid $(\mathcal{G},\nu)$, with a fixed quasi-invariant measure $\mu$ on the units $\mathcal{G}^{(0)}$. Denote by $s,t:\mathcal{G} \rightarrow \mathcal{G}^{(0)}$ the source and the target, respectively. Without loss of generality, we are going to consider $\nu$ as a probability measure with $s_\ast \nu=t_\ast \nu=\mu$. Let 
$$
\theta:X \rightarrow \mathcal{G} 
$$
be a measurable function and consider the composition
$$
q:X \rightarrow \mathcal{G}^{(0)}, \ \ q=s \circ \theta. 
$$
We are going to assume that:
\begin{enumerate}
\item the map $q$ satisfies $q_\ast(m)=\mu$,
\item for every $k \in \mathbb{Z}$, it holds that $s(\theta(T^kx))=t(\theta(T^{k-1}x))$. 
\end{enumerate}
When $\theta$ satisfies the two properties above, we say that it is a \emph{compatible map}.

If we denote by $\mathbb{Z} \ltimes X$ the semidirect groupoid determined by $T$, we can consider the following map
$$
\sigma: \mathbb{Z} \ltimes X \rightarrow \mathcal{G},
$$
\begin{equation}\label{eq:theta:cocycle}
\sigma(n,x):=
\begin{cases}
\theta(T^{n-1}x) \ldots \theta(Tx) \theta(x), \ \ &\textup{if $n >0$},\\
s(\theta(x)), \ \ & \textup{if $n=0$},\\
\theta(T^{n}x)^{-1}\ldots \theta(T^{-1}x)^{-1}, \ \ &\textup{if $n<0$}.
\end{cases}
\end{equation}
When $n$ is either positive or negative, the above multiplication makes sense because we assumed that $s(\theta(T^kx))=t(\theta(T^{k-1}x))$ for every $k \in \mathbb{Z}$.  A simple calculation shows that $\sigma$ is actually a measurable morphism between groupoids. If we denote by $\sigma_n(x):=\sigma(n,x)$, the fact that $\sigma$ is a morphism can be rewritten as
\begin{equation}\label{eq:sigma:morphism}
\sigma_{n+k}(x)=\sigma_n(T^kx)\sigma_k(x),
\end{equation}
for every $n,k \in \mathbb{Z}$ and $x \in X$.  Additionally, it is easy to verify that 
$$
s(\sigma_n(x))=s(\theta(x)),
$$
for every $n \in \mathbb{Z}$ and every $x \in X$. If we denote by 
$$
\Omega:=\{ (\omega_i)_{i \in \mathbb{Z}} \ | \ \omega_i \in \mathcal{G}, \ \ s(\omega_i)=s(\omega_0) \ \ \forall i \in \mathbb{Z} \},
$$
we can naturally define
$$
i:X \rightarrow \Omega, \ \ \ i(x)=(\sigma_n(x))_{n \in \mathbb{Z}}. 
$$

If $\mathcal{F}$ denotes the $\sigma$-algebra generated by $\theta$ (\emph{i.e.} the smallest $\sigma$-algebra such that $\theta$ is measurable), up to replacing $X$ with a suitable factor, we can suppose that the $\sigma$-algebra on $X$ coincides with 
$$
\mathcal{F}_{-\infty}^\infty:= \bigvee_{k=-\infty}^\infty T^{-k}\mathcal{F}.
$$
Thanks to this substitution, the map $i:X \rightarrow \Omega$ becomes injective. As a consequence, \textbf{throughout the rest of the paper we are going to assume that $i$ is injective}. Equivalently, we replace $X$ with his factor.

If
$$
X {}_q \ast_s \mathcal{G}:=\{ (x,g) \in X \times \mathcal{G} \ | \ q(x)=s(g) \}
$$
is the fiber product over $q:X \rightarrow \mathcal{G}^{(0)}$ and $s:\mathcal{G} \rightarrow \mathcal{G}^{(0)}$, we can define the following map
$$
j:X{}_q \ast_s \mathcal{G} \rightarrow \Omega, \ \ \ j(x,g)=(\sigma_n(x)g^{-1})_{n \in \mathbb{Z}}. 
$$
The above definition makes sense since we have that
$$
s(\sigma_n(x))=s(\theta(x))=q(x)=s(g)=t(g^{-1}). 
$$
Now we want to endow the fiber product $X{}_q \ast_s \mathcal{G}$ with a measure. Since we assumed that $q_\ast(m)=\mu$, by \cite[Theorem 2.1]{hahn} we have a natural disintegration 
$$
m=\int_{\mathcal{G}^{(0)}}m_a d\mu(a). 
$$
In a similar way, on the ergodic groupoid $\mathcal{G}$ we have a disintegration of $\nu$ along the source map given by
$$
\nu=\int_{\mathcal{G}^{(0)}} \nu_a d\mu(a). 
$$
We can define a measure on $X{}_q \ast_s \mathcal{G}$ by setting
$$
m \ast \nu:=\int_{\mathcal{G}^{(0)}} m_a \otimes \nu_a d\mu(a). 
$$
The map $j$ allows us to define the pushforward measure
$$
\nu_\Omega:=j_\ast(m \ast \nu),
$$
so that the map of measure spaces
$$
j:(X{}_q \ast_s \mathcal{G}, m \ast \nu) \rightarrow (\Omega,\nu_\Omega)
$$
becomes a Lebesgue isomorphism. We call $(\Omega,\nu_\Omega)$ the space of \emph{random walks on $\mathcal{G}$ driven by the space $(X,m)$} or, for short, the space of \emph{data driven random walks}.  

Denote by $s_\Omega:\Omega \rightarrow \mathcal{G}^{(0)}, \ \ s_\Omega((\omega_i)_{i \in \mathbb{Z}})=s(\omega_0)$ the anchor map given by the source of the sequence. The space $\Omega$ admits two natural commuting actions:
\begin{enumerate}
\item a $\mathbb{Z}$-action generated by the shift
$$
\tau:\Omega \rightarrow \Omega, \ \ \ \tau((\omega_i)_{i \in \mathbb{Z}}):=(\omega_{i+1})_{i \in \mathbb{Z}}. 
$$
\item a $\mathcal{G}$-action defined by
$$
\Omega {}_{s_\Omega} \ast_s \mathcal{G} \rightarrow \Omega, \ \ \ ((\omega_i)_{i \in \mathbb{Z}},g) \mapsto (\omega_i g^{-1})_{i \in \mathbb{Z}}. 
$$
\end{enumerate}

\begin{lemma}\label{lemma:misura:tauinv}
Consider the space $(\Omega,\nu_\Omega)$ of data driven random walks. The measure class of $\nu_\Omega$ is $\tau$-invariant, namely we have that 
$$
\tau_\ast(\nu_\Omega) \sim \nu_\Omega. 
$$
\end{lemma}

\begin{proof}
Since $\nu_\Omega=j_\ast(m \ast \nu)$, we start looking at the effect of $\tau$ on the image of $j$. Given an element $(x,g) \in X{}_q \ast_s \mathcal{G}$ we have that
\begin{align*}
\tau(j(x,g))&=\tau(\sigma_n(x)g^{-1})_{n \in \mathbb{Z}}=(\sigma_{n+1}(x)g^{-1})_{n \in \mathbb{Z}}\\
&=(\sigma_n(Tx)\theta(x)g^{-1})_{n \in \mathbb{Z}}\\
&=j(Tx,g\theta(x)^{-1}),
\end{align*}
where we moved from the first line to the second one by exploiting Equation \eqref{eq:sigma:morphism}. The fact that the measure class of $\nu_\Omega$ is $\tau$-fixed is equivalent to verifying that the class of $m \ast \nu$ is fixed by the transformation
$$
S:X{}_q \ast_s \mathcal{G} \rightarrow X{}_q \ast_s \mathcal{G},  \ \ S(x,g)=(Tx,g\theta(x)^{-1}). 
$$
Before doing the computation, we want to observe that we can write $m \ast \nu$ as follows
\begin{equation}\label{eq:disintegration:m}
m \ast \nu=\int_X \nu_{q(x)}dm(x). 
\end{equation}
Let $E$ be a measurable subset of $X{}_q \ast_s \mathcal{G}$. We need to show that $(m \ast \nu)(E)=0$ if and only if  $(m \ast \nu)(S^{-1}(E))=0$. Assume that $(m \ast \nu)(E)=0$. Given $x \in X$, we set
$$
E_{x}:=\{g \in \mathcal{G} \ | \ (x,g) \in E \}.
$$
Since $E$ is a null set, thanks to Equation \eqref{eq:disintegration:m} we must have
\begin{equation}\label{eq:E:disintegration}
\nu_{q(x)}(E_x)=0,
\end{equation}
for $m$-almost every $x \in X$. We can now look at the set $S^{-1}(E)$: given $x \in X$, we have that
$$
S^{-1}(E)_x:=\{g \in \mathcal{G} \ | S(x,g)=(Tx,g\theta(x)^{-1}) \in E\}=E_{Tx} \cdot \theta(x). 
$$
As a consequence, it holds that
$$
\nu_{q(x)}(S^{-1}(E)_x)=\nu_{q(x)}(E_{Tx} \cdot \theta(x)),
$$
and since $\theta(x)^{-1}_\ast \nu_{q(x)} \sim \nu_{q(Tx)}$, we have that $\nu_{q(x)}(E_{Tx} \cdot \theta(x))=0$ if and only if $\nu_{q(Tx)}(E_{Tx})=0$.
The condition $(m \ast \nu)(S^{-1}(E))=0$ is equivalent to 
$$
\nu_{q(x)}(S^{-1}(E)_x)=0,
$$
for $m$-almost every $x \in X$. By the quasi invariance of the disintegration $\{\nu_a\}_{a \in \mathcal{G}^{(0)}}$, we saw that this is equivalent to 
$$
\nu_{q(Tx)}(E_{Tx})=0,
$$
for $m$-almost every $x \in X$. Since $T$ fixes $m$, the claim follows by Equation \eqref{eq:E:disintegration}. The converse follows by reversing the argument. This concludes the proof. 
\end{proof}

\begin{oss}\label{rem:disintegration:star}
In the proof of the previous lemma we exploited the fact that the measure $m \ast \nu$ admits several equivalent expressions, namely
\begin{align*}
m \ast \nu&=\int_{\mathcal{G}^{(0)}} m_a \otimes \nu_a d\mu(a)\\
&=\int_X \nu_{q(x)} dm(x)\\
&=\int_\mathcal{G} m_{s(g)} d\nu(g). 
\end{align*}
\end{oss}

\begin{lemma}\label{lem:misura:ginv}
Consider the space $(\Omega,\nu_\Omega)$ of data driven random walks. There exists a disintegration $\{\nu_{\Omega,a}\}_{a \in \mathcal{G}^{(0)}}$ of $\nu_\Omega$ with respect to $s_\Omega$ which is  quasi $\mathcal{G}$-invariant, namely
$$
g_\ast \nu_{\Omega,s(g)} \sim \nu_{\Omega,t(g)}. 
$$ 
\end{lemma}

\begin{proof}
We start noticing that there exists a target map on $X{}_q\ast_s \mathcal{G}$ given by 
$$\mathfrak{t}:X{}_q \ast_s \mathcal{G} \rightarrow \mathcal{G}^{(0)}, \ \ \mathfrak{t}(x,g)=t(g),$$
such that $\mathfrak{t}_\ast(m \ast \nu)=t_\ast(\nu)= \mu$ (since $m \ast \nu$ is sent to $\nu$ via the projection on the second coordinate). By \cite[Theorem 2.1]{hahn} there must exist a $\mathfrak{t}$-disintegration for $m \ast \nu$. If $\{\nu^a\}_{a \in \mathcal{G}^{(0)}}$ is the disintegration of $\nu$ with respect to the target on $\mathcal{G}$, we have that
$$
m \ast \nu=\int_{\mathcal{G}} m_{s(g)} d\nu(g)=\int_{\mathcal{G}^{(0)}} \int_{\mathcal{G}} m_{s(g)}d\nu^a(g)d\mu(a),
$$
where we exploited the last way of writing $m \ast \nu$ in Remark \ref{rem:disintegration:star}. By the uniqueness of the disintegration, the family $\{\lambda^a\}_{a \in \mathcal{G}^{(0)}}$ given by 
$$
\lambda^a=\int_{\mathcal{G}} m_{s(g)}d\nu^a(g). 
$$
is the $\mathfrak{t}$-disintegration of $m \ast \nu$. If we set 
$$
j_\ast(\lambda^a)=\nu_{\Omega,a},
$$
we have that
$$
\nu_\Omega=j_\ast(m \ast \nu)=\int_{\mathcal{G}^{(0)}} j_\ast(\lambda^a) d\mu(a)=\int_{\mathcal{G}^{(0)}} \nu_{\Omega,a}d\mu(a), 
$$
namely we obtained a disintegration with respect to $s_\Omega$ (since we have that $s_\Omega(j(x,g))=\mathfrak{t}(x,g)$). 

We want to show that the obtained disintegration $\{\nu_{\Omega,a}\}_{a \in \mathcal{G}^{(0)}}$ is quasi $\mathcal{G}$-invariant. Given $h \in \mathcal{G}$, we denote the left multiplication by
$$
\ell_h:\mathfrak{t}^{-1}(s(h)) \rightarrow \mathfrak{t}^{-1}(t(h)), \ \ \ell_h(x,g)=(x,hg),
$$
and by 
$$
\alpha_h:s_\Omega^{-1}(s(h)) \rightarrow s_\Omega^{-1}(t(h)), \ \ \alpha_h((\omega_i)_{i \in \mathbb{Z}})=(\omega_i h^{-1})_{i \in \mathbb{Z}},
$$
the action induced by $h$ on $\Omega$. We can observe that
\begin{equation}\label{eq:h:commuta}
j(\ell_h(x,g))=\alpha_h( j(x,g)). 
\end{equation}
Since $\{\nu^a\}_{a \in \mathcal{G}^{(0)}}$ is quasi-invariant, it is easy to verify that 
$$
(\ell_h)_\ast(\lambda^{s(h)}) \sim \lambda^{t(h)}. 
$$
As a consequence we have that
\begin{align*}
(\alpha_h)_\ast(\nu_{\Omega,s(h)})&=((\alpha_h)_\ast \circ j_\ast) (\lambda^{s(h)})\\
&=(j_\ast \circ (\ell_h)_\ast)(\lambda^{s(h)})\\
& \sim j_\ast(\lambda^{t(h)})=\nu_{\Omega,t(h)},  
\end{align*}
where we used Equation \eqref{eq:h:commuta} to move from the first line to the second one. This concludes the proof. 
\end{proof}

\begin{defn}[Data driven boundary]\label{def:data:driven:boundary}
Given a standard probability space $(X,m)$ with a measure preserving $\mathbb{Z}$-action and an ergodic groupoid $(\mathcal{G},\nu)$, let $(\Omega,\nu_\Omega)$ be the space of random walks on $(\mathcal{G},\nu)$ driven by $(X,m)$. The \emph{data driven boundary} associated to $(\Omega,\nu_\Omega)$ is the quotient
$$
(E,\eta):=(\Omega,\nu_\Omega) \sslash \tau,
$$
namely the space of ergodic components of $(\Omega,\nu_\Omega)$ with respect to $\tau$ (see Section \ref{sec:factors:ext}). 
\end{defn}

Let $\beta:(\Omega,\nu_\Omega) \rightarrow (E,\eta)$ be the quotient map. Since $\tau$ acts by preserving the fibers of the map $s_\Omega$, the space $(E,\eta)$ is fibered over $\mathcal{G}^{(0)}$ as well. More precisely, we can define 
$$
s_E:E \rightarrow \mathcal{G}^{(0)}, \ \ \ s_E([(\omega_i)_{i \in \mathbb{Z}}])=s_\Omega((\omega_i)_{i \in \mathbb{Z}}). 
$$
There is also a natural action of $\mathcal{G}$ on $E$ given by
$$
E{}_{s_E}\ast_s \mathcal{G} \rightarrow E, \ \ ([(\omega_i)_{i \in \mathbb{Z}}],g) \mapsto [(\omega_ig^{-1})_{i \in \mathbb{Z}}]. 
$$
Finally, by setting
$$
\eta^a:=\beta_\ast(\nu_{\Omega,a}),
$$
we obtain that $\{\eta^a\}_{a \in \mathcal{G}^{(0)}}$ is a disintegration of $\eta$ with respect to $s_E$ which is quasi $\mathcal{G}$-invariant, since the projection $\beta$ is $\mathcal{G}$-equivariant. 

We want to extend the same construction to the factors $X_\pm$ described in Section \ref{sec:factors:ext}. More precisely, we denote by $(X_+,m_+)$ the \emph{positive factor} with transformation $T_+:X_+\rightarrow X_+$ determined by the sub-$\sigma$-algebra
$$
\mathcal{F}_0^\infty:=\bigvee_{k=0}^\infty T^{-k}\mathcal{F},
$$
where $\mathcal{F}$ is again the $\sigma$-algebra generated by $\theta$. In a similar way, we denote by $(X_-,m_-)$ the \emph{negative factor} with transformation $T_-:X_-\rightarrow X_-$ determined by the sub-$\sigma$-algebra
$$
\mathcal{F}_{-\infty}^{-1}:=\bigvee_{k=-\infty}^{-1} T^{-k} \mathcal{F}. 
$$
Let $p_\pm:X \rightarrow X_\pm$ be the corresponding projections. Given $n \geq 0$, the function $\sigma_n:X \rightarrow \mathcal{G}$ is $\mathcal{F}_0^\infty$-measurable and hence we have an induced function $\sigma_n:X_+ \rightarrow \mathcal{G}$, where we still use the same symbol with an abuse of notation. In a similar way, for $n \leq 0$, the function $\sigma_n:X \rightarrow \mathcal{G}$ is $\mathcal{F}_{-\infty}^{-1}$-measurable and we have an induced function $\sigma_n:X_- \rightarrow \mathcal{G}$. For the particular case of $n=0$, we want just to remind the reader that $\sigma_0(x)=s(\theta(x))=t(\theta(T^{-1}x))$. We can set
$$
q_\pm:X_\pm \rightarrow \mathcal{G}^{(0)}, \ \ q_\pm(x):=s(\sigma_0(x)), 
$$
and we obtain that:
\begin{enumerate}
\item the maps $q_\pm$ satisfy $(q_\pm)_\ast(m_\pm)=\mu$,
\item for every $k > 0$ we have that $s(\theta(T^k_+x))=t(\theta(T^{k-1}_+x))$, for $x \in X_+$,
\item for every $k >0$, we have that $t(\theta(T^k_-x))=s(\theta(T^{k-1}_-x))$, for $x \in X_-$. 
\end{enumerate}

We define
$$
\Omega_+:=\{(\omega_i)_{i=0}^\infty \ | \ \omega_i \in \mathcal{G}, \ s(\omega_i)=s(\omega_0)\},
$$
with positive shift operator 
$$
\tau_+:\Omega_+ \rightarrow \Omega_+, \ \ \tau_+((\omega_i)_{i=0}^\infty)=(\omega_{i+1})_{i=0}^\infty,
$$
and similarly
$$
\Omega_-:=\{(\omega_i)_{i=-\infty}^{0} \ | \ \omega_i \in \mathcal{G}, \ s(\omega_i)=s(\omega_{0})\}, 
$$
with negative shift operator
$$
\tau_-:\Omega_- \rightarrow \Omega_-, \ \ \tau_-((\omega_i)_{i=-\infty}^{0})=(\omega_{i-1})_{i=-\infty}^{0}. 
$$

If we consider the fiber products 
$$
X_\pm {}_{q_\pm} \ast_s \mathcal{G}:=\{(x,g) \in X_\pm \times \mathcal{G} \ | \ q_\pm(x)=s(g) \}, 
$$
we can define the maps
$$
j_+:X_+{}_{q_+} \ast_s \mathcal{G} \rightarrow \Omega_+, \ \ j_+(x,g)=(\sigma_n(x)g^{-1})_{n \geq 0} 
$$
$$
j_-:X_-{}_{q_-} \ast_s \mathcal{G} \rightarrow \Omega_-, \ \ j_-(x,g)=(\sigma_n(x)g^{-1})_{n \leq 0},
$$
and similarly the maps
$$
i_+:X_+ \rightarrow \Omega_+, \ \ i_+(x)=(\sigma_n(x))_{n=0}^\infty,
$$
$$
i_-:X_- \rightarrow \Omega_-, \ \ i_-(x)=(\sigma_n(x))_{n=-\infty}^{0}. 
$$
By setting
$$
m_\pm \ast \nu:=\int_{X_\pm} \nu_{q_\pm(x)}dm_\pm(x),
$$
we consider the corresponding pushforward measures 
$$
\nu_\pm:=(j_\pm)_\ast(m_\pm \ast \nu)
$$
on $\Omega_\pm$. Following the same strategy as in the proofs of Lemma \ref{lemma:misura:tauinv} and Lemma \ref{lem:misura:ginv}, one can prove that the measure class of $\nu_\pm$ is fixed by $\tau_\pm$ (respectively) and $\nu_\pm$ admits a quasi $\mathcal{G}$-invariant disintegration.

\begin{defn}[Data driven past and future boundaries]\label{future:past:boundary}
Given a standard probability space $(X,m)$ with a measure preserving $\mathbb{Z}$-action and an ergodic groupoid $(\mathcal{G},\nu)$, we call $(\Omega_\pm,\nu_\pm)$ the space of \emph{future/past random walks} on $(\mathcal{G},\nu)$ driven by $(X,m)$. The \emph{data driven future/past boundary} is the measure quotient 
$$
(E_\pm,\eta_\pm):=(\Omega_\pm,\nu_\pm) \sslash \tau_\pm,
$$
namely the space of ergodic components of $(\Omega_\pm,\nu_\pm)$ with respect to $\tau_\pm$ (see Section \ref{sec:factors:ext}). 
\end{defn}

Let $\beta_\pm:(\Omega_\pm,\nu_\pm) \rightarrow (E_\pm,\eta_\pm)$ be the quotient maps. The spaces $(E_\pm,\eta_\pm)$ are both fibered over $\mathcal{G}^{(0)}$  and endowed with a natural $\mathcal{G}$-action. Also in this context, if we set
$$
\eta_\pm^a:=(\beta_\pm)_\ast(\nu_{\pm,a}),
$$ 
we obtain a disintegration of $\eta_\pm$ with respect to the natural source map which is quasi $\mathcal{G}$-invariant. 

By letting
$$
r_+:\Omega \rightarrow \Omega_+, \ \ \ r_+((\omega_i)_{i \in \mathbb{Z}})=(\omega_i)_{i \geq 0},  
$$
$$
r_-:\Omega \rightarrow \Omega_-, \ \ \ r_-((\omega_i)_{i \in \mathbb{Z}})=(\omega_i)_{i \leq 0}, 
$$
we can define the maps $\alpha_\pm:\Omega \rightarrow E_\pm, \ \alpha_\pm(\omega):=\beta_\pm(r_\pm(\omega))$. In this way, there exists a fibered function
$$
\alpha_+ \ast \alpha_-:\Omega \rightarrow E_+ \ast E_-,
$$
where the latter fiber product is done over the associated anchor maps. 

\begin{defn}\label{future:past:condition}
Let $(X,m)$ be a standard probability space with a measure preserving $\mathbb{Z}$-action and consider an ergodic groupoid $(\mathcal{G},\nu)$.  Following Bader and Furman \cite{BF:apafi}, we say that we have the \emph{asymptotic past and future independence condition} (APF) if it holds that
\begin{equation}\label{eq:apafi}
(\alpha_+ \ast \alpha_-)_\ast(\nu_\Omega) \sim \eta_+ \ast \eta_-.
\end{equation} 
\end{defn}

\begin{es}[Poisson boundaries]\label{es:fundamental:example}
Let $(\mathcal{G},\nu)$ be a discrete ergodic groupoid and consider a probability measure $\pi$ such that $s_\ast \pi=t_\ast \pi=\mu$ and $\pi \sim \nu$. We define the spaces
$$
X_+:=\{(\omega_i)_{i=0}^\infty \ | \ \omega_i \in \mathcal{G}, \ \ s(\omega_i)=t(\omega_{i-1}) \},
$$
$$
X_-:=\{(\omega_i)_{i=-\infty}^{-1} \ | \ \omega_i \in \mathcal{G}, \ \ s(\omega_i)=t(\omega_{i-1}) \},
$$
with the shift operators
$$
T_+((\omega_i)_{i=0}^\infty)=(\omega_{i+1})_{i=0}^\infty, \ \ T_-((\omega_i)_{i=-\infty}^{-1})=(\omega_{i-1})_{i=-\infty}^{-1}. 
$$
Both spaces $X_\pm$ admit natural anchor maps given by
$$
q_+:X_+ \rightarrow \mathcal{G}^{(0)}, \ \ q_+((\omega_i)_{i=0}^\infty)=s(\omega_0),
$$
$$
q_-:X_- \rightarrow \mathcal{G}^{(0)}, \ \ q_-((\omega_i)_{i=-\infty}^{-1})=t(\omega_{-1}). 
$$
We now want to define measures on $X_\pm$. If $\varphi_0, \ldots, \varphi_k:\mathcal{G} \rightarrow \mathbb{R}$ are bounded Borel functions, we can define a measure $\pi^+$ on $X_+$ as follows
$$
\int_{X_+} (\varphi_0 \cdot \ldots \cdot \varphi_k)(\omega)d\pi^+(\omega):=\int_{\mathcal{G}}\ldots\int_{\mathcal{G}}\varphi_k(\omega_k)\cdot \ldots \cdot \varphi_0(\omega_0)d\pi_{t(\omega_{k-1})}(\omega_k)\ldots d\pi_{t(\omega_0)}(\omega_1)d\pi(\omega_0),
$$
where $\pi=\int_{\mathcal{G}^{(0)}} \pi_ad\mu(a)$ is the disintegration of $\pi$ with respect to the source of $\mathcal{G}$. The measure $\pi^-$ is similarly defined on $X_-$, up to taking coordinate-wise inverses. This allows us to define a measure on the space 
$$
X=\{(\omega_i)_{i \in \mathbb{Z}} \ | \ \omega_i \in \mathcal{G} \ , \ s(\omega_i)=t(\omega_{i-1}) \}. 
$$
Since the latter space is precisely the fiber product of $X_+$ and $X_-$ with respect to the anchor maps, we are allowed to define
$$
\pi^{\infty}:=\int_{\mathcal{G}^{(0)}} \pi^+_{a} \otimes \pi^-_{a} d\mu(a). 
$$
A direct computation shows that the measure $\pi^\infty$ is invariant with respect to the shift operator 
$$
T:X \rightarrow X, \ \  T((\omega_i)_{i \in \mathbb{Z}})=(\omega_{i+1})_{i \in \mathbb{Z}}. 
$$
Moreover, we have a measurable map from $X$ to $\mathcal{G}$ given by 
$$
\theta:X \rightarrow \mathcal{G}, \ \ \ \theta((\omega_i)_{i \in \mathbb{Z}})=\omega_0, 
$$
which respects the condition $s(\theta(T^k(\omega)))=t(\theta(T^{k-1}\omega))$. In this context the measurable representation $\sigma: \mathbb{Z} \ltimes X \rightarrow \mathcal{G}$ boils down to the following function
$$
\sigma(n,\omega):=
\begin{cases}
\omega_{n-1}\cdot \ldots \cdot \omega_1 \cdot \omega_0, \ \ &n>0,\\
s(\omega_0), \ \ &n=0\\
\omega_{n}^{-1}\cdot \ldots \cdot \omega_{-1}^{-1}, \ \ &n<0
\end{cases}
$$
If we set $q:X \rightarrow \mathcal{G}^{(0)}, \ q(\omega)=s(\omega_0)$, we can define
$$
j:X{}_q \ast_s \mathcal{G} \rightarrow \Omega, \ \ j(\omega,g)=(\sigma_n(\omega)g^{-1})_{n \in \mathbb{Z}}
$$
and obtain the measure $\nu_\Omega$ by setting
$$
\nu_\Omega=j_\ast(\pi^\infty \ast \nu)=\mathbb{P}_{\check{\nu}} \ast \check{\mathbb{P}}_{\check{\nu}}
$$
Here $\mathbb{P}_{\check{\nu}}$ and $\check{\mathbb{P}}_{\check{\nu}}$ are the Markov measures associated to the invariant Markov process generated by $\pi$ and $\check{\pi}$ with initial distribution $\check{\nu}$, respectively (see \cite{sarti:savini:boundaries} for more details). The fiber product $\mathbb{P}_{\check{\nu}} \ast \check{\mathbb{P}}_{\check{\nu}}$ is done with respect to the map $\gamma_\pm:\Omega_\pm \rightarrow \mathcal{G}, \ \gamma_\pm(\omega)=\omega_0$ and observing that $\Omega \cong \Omega_+ {}_{\gamma_+}\ast_{\gamma_-} \Omega_-$ as Borel spaces. 

In this context, the data driven future/past boundaries $(E_\pm,\eta_\pm)$ are precisely the Poisson boundaries associated to the invariant Markov process generated by $\pi$ with initial distribution $\check{\nu}$, studied together with Sarti in \cite{sarti:savini:boundaries}. The occurrence of $\check{\nu}$ instead of $\nu$ relies on the choice to fix as anchor maps the compositions with the source $s:\mathcal{G} \rightarrow \mathcal{G}^{(0)}$ and not with the target. 

Condition (APF) of Definition \ref{future:past:condition} is satisfied. Indeed, by setting 
$$
\lambda^+_g:=(\beta_+)_\ast(\mathbb{P}_g), \ \ \ \lambda^-_g:=(\beta_-)_\ast(\check{\mathbb{P}}_g),
$$
where $\mathbb{P}_g$ and $\check{\mathbb{P}}_g$ are the Markov measures pointed at $g$, we have that
$$
\lambda^{\pm}_g \sim \eta^{\pm}_{s(g)},
$$
whence the statement. 
\end{es}

\begin{es}[Skew-products]\label{es:skew:product}
Let $\Gamma$ be a discrete countable group with a probability measure $\lambda$ equivalent to the counting measure. Consider a standard probability space $(X,m)$ with a measure preserving $\mathbb{Z}$-action generated by $T$. Suppose that we have a measurable map $f:X \rightarrow \Gamma$. If we denote by $\sigma^f:\mathbb{Z} \ltimes X \rightarrow \Gamma, \ \sigma_n^f(x):=\sigma^f(n,x)$ the cocycle generated by $f$ as in Equation \eqref{eq:theta:cocycle}, we know that the map 
$$
j_f:X \times \Gamma \rightarrow \Omega_\Gamma=\Gamma^{\mathbb{Z}}, \ \ \ j_f(x,\gamma):=(\sigma_n^f(x)\gamma^{-1})_{n \in \mathbb{Z}}
$$
allows us to endow $\Gamma^{\mathbb{Z}}$ with the measure $\nu_\Gamma:=(j_f)_\ast(m \otimes \lambda)$ and, by taking the quotient of the ergodic components with respect to the time shift, we obtain the data driven boundary $(E_\Gamma,\eta_\Gamma)$. Something analogous can be done with either the positive factor $(X_+,m_+)$ or the negative factor $(X_-,m_-)$ to build the data driven future boundary $(E_{\Gamma,+},\eta_{\Gamma,+})$ and the data driven past boundary $(E_{\Gamma,-},\eta_{\Gamma,-})$, respectively. We are going to suppose that condition (APF) is satisfied, namely 
$$
(\alpha_{\Gamma,+} \times \alpha_{\Gamma,-})_\ast(\nu_{\Gamma}) \sim \eta_{\Gamma,+} \otimes \eta_{\Gamma,-}, 
$$
where $\alpha_{\Gamma,\pm}:\Omega_\Gamma \rightarrow E_{\Gamma,\pm}$ are the natural quotient projections. By following Example \ref{es:fundamental:example}, this happens for instance when we fix $(X,m)=(\Gamma^\mathbb{Z},\lambda^{\otimes \mathbb{Z}})$, the function $f$ is the projection on the $0$-th coordinate and we assume that $T$ is precisely the shift operator.

Let $(Z,\zeta)$ be a standard probability space with a measure preserving ergodic $\Gamma$-action. There exists a natural $\mathbb{Z}$-action on the product space $(X \times Z, m \otimes \zeta)$ given by the formula
$$
T^n_f(x,z):=(T^nx,\sigma_n^f(x)z), \ \ \ \textup{for $n \in \mathbb{Z}, x \in X, z \in Z$.}
$$
We call the new dynamical system $(X \times Z, m \otimes \zeta, T_f)$ the \emph{skew-product} between $X$ and $Z$ along $f$.

Now we can consider the semidirect groupoid $(\mathcal{G},\nu):=(\Gamma \ltimes Z, \lambda \otimes \zeta)$ and the measurable map 
$$
\theta:X \times Z \rightarrow \mathcal{G}, \ \ \ \theta(x,z):=(f(x),z).
$$
It is immediate to verify that $\theta$ is a compatible map. Indeed, the composition $q=s \circ \theta$ boils down to the projection on the second factor, namely
$$
q:X \times Z \rightarrow Z, \ \ \ q(x,z)=z,
$$
and $q_\ast(m \otimes \zeta)=\zeta$. Moreover, the definition of $\sigma^f_k$ implies that 
$$
s(\theta(T^k_f(x,z)))=t(\theta(T^{k-1}_f(x,z)))=\sigma^k_f(x)z,
$$
for all $k \in \mathbb{Z}, x \in X, z \in Z$. 

In this context, we can reproduce the construction of the data driven boundaries. We start observing that the fiber product $(X \times Z) {}_q\ast_s \mathcal{G}$ is actually isomorphic as measure space to $(X \times \Gamma \times Z, m \otimes \lambda \otimes \zeta)$ and we have that
$$
j_\theta:X \times \Gamma \times Z \rightarrow \Omega_{\mathcal{G}} = \Gamma^{\mathbb{Z}} \times Z, \ \ \ j_\theta(x,\gamma,z):=((\sigma_n^f(x)\gamma^{-1})_{n \in \mathbb{Z}},\gamma z)=(j_f(x,\gamma),\gamma z).
$$
The fact that $\zeta$ is fixed by the $\Gamma$-action implies that 
$$
\nu_{\mathcal{G}}=(j_\theta)_\ast(m \otimes \lambda \otimes \zeta)=(j_f)_\ast(m \otimes \lambda) \otimes \zeta=\nu_\Gamma \otimes \zeta.
$$
By taking the quotient of ergodic components with respect to the bilateral time shift for $\Omega_{\mathcal{G}}$, we have the following factorization
$$
(E_{\mathcal{G}},\eta_{\mathcal{G}})=(E_{\Gamma} \times Z,\eta_{\Gamma} \otimes \zeta).
$$
A similar procedure implies that the data driven future boundary and the data driven past boundary are given by 
$$
(E_{\mathcal{G},\pm},\eta_{\mathcal{G},\pm})=(E_{\Gamma,\pm} \times Z,\eta_{\Gamma,\pm}\otimes \zeta).
$$
As a consequence, if condition (APF) holds in the case of the group $\Gamma$ and the map $f$, then the same condition is still valid for the semidirect groupoid $\mathcal{G}$ and the map $\theta$.
\end{es}

\subsection{Correspondence of invariant functions}\label{sec:correspondence:EX}

We retain the same notation adopted in Section \ref{sec:data:driven:walks}. 

\textbf{From now until the end of the paper we are going to assume that the groupoid $\mathcal{G}$ is discrete}. 


Let $V$ be a Borel $\mathcal{G}$-space. Given a Lebesgue $\mathcal{G}$-space $(Y,n)$ (see Definition \ref{def:lebesgue:g:space}), we define the space of (classes of ) $\mathcal{G}$-\emph{equivariant} measurable functions as
$$
\mathrm{L}^0(Y,V)^\mathcal{G}:=\{ \varphi:Y \rightarrow V \ | \ \varphi(gb)=g\varphi(b), \ \textup{for almost every $g \in \mathcal{G}$} \}.
$$
In a similar way, we define the space of (classes of) $\theta$-\emph{equivariant} measurable functions as
$$
\mathrm{L}^0(X,V)^\theta:=\{ f:X \rightarrow V \ | \ f(Tx)=\theta(x)f(x)\},
$$
$$
\mathrm{L}^0(X_+,V)^\theta:=\{ f:X_+ \rightarrow V \ | \ f(T_+x)=\theta(x)f(x)\},
$$
$$
\mathrm{L}^0(X_-,V)^\theta:=\{f:X_- \rightarrow V \ | \ \theta(T^{-1}x)f(T_-x)=f(x)\}.
$$

\begin{thm}\label{teor:correspondence:EX}
Fix a Borel $\mathcal{G}$-space $V$. Let $(E,\eta)$ be the boundary of random walks on a discrete ergodic groupoid $(\mathcal{G},\nu)$ driven by the probability space $(X,m)$. There exists a bijection 
$$
\Psi:\mathrm{L}^0(E,V)^\mathcal{G} \rightarrow \mathrm{L}^0(X,V)^\theta.
$$
In a similar way, if $(E_\pm,\eta_\pm)$ are future and past boundaries, we have similar bijections 
$$
\Psi_\pm:\mathrm{L}^0(E_\pm,V)^{\mathcal{G}} \rightarrow \mathrm{L}^0(X_\pm,V)^\theta.
$$
Additionally, those bijections are natural with respect to the space $V$ and they fit into the following commutative diagram
\begin{center}
\begin{tikzcd}
  \mathrm{L}^0(E_\pm,V)^{\mathcal{G}} \arrow[rr, "\Psi_\pm"] \arrow[d, "\pi_\pm"] && \mathrm{L}^0(X_\pm,V)^\theta \arrow[d, "p_{\pm}"]\\
  \mathrm{L}^0(E,V)^{\mathcal{G}} \arrow[rr, "\Psi"] && \mathrm{L}^0(X,V)^\theta. 
  \end{tikzcd}
\end{center}
\end{thm}

\begin{proof}
We are going to prove the existence of the map $\Psi$, since the proof for the maps $\Psi_\pm$ is the same. 

We start with an element $\varphi:E \rightarrow V$ which is $\mathcal{G}$-equivariant. We can lift $\varphi$ to a map $\widehat{\varphi}:\Omega \rightarrow V$ which is $\tau$-invariant and $\mathcal{G}$-equivariant. We define 
$$
f:X \rightarrow V, \ \ f(x):=\widehat{\varphi}(i(x)). 
$$
We start observing that $f$ makes sense. Indeed the function 
$$
i^\ast:\mathrm{L}^0(\Omega,V) \rightarrow \mathrm{L}^0(X,V), \ \ \ i^\ast(f):=f \circ i,
$$
is well-defined. To show this claim, take two measurable functions $f,g$ equivalent on $\Omega$. We need to show that $i^\ast(f)$ and $i^\ast(g)$ are equivalent on $X$. By assumption, there exists a null $\nu_\Omega$-measure subset $N \subset \Omega$ where $f$ and $g$ differ. Equivalently $M:=j^{-1}(N)$ has null $(m \ast \nu)$-measure in $X {}_q\ast_s \mathcal{G}$. We can write
$$
(m \ast \nu)(M)=\int_X \nu_{q(x)}(M)dm(x).
$$
By the discreteness assumption, $\nu_{q(x)}$ is equivalent to the counting measure, so $M_x:=\{ g \in \mathcal{G} \ | \ (x,g) \in M\}$ is empty for almost $m$-every $x \in X$. In particular it does not contain $q(x)$ and the claim follows. As a consequence $m(i^{-1}(N))=0$, as claimed.

We want to prove that $f$ is $\theta$-equivariant. 
\begin{align*}
f(Tx)&=\widehat{\varphi}(i(Tx))=\widehat{\varphi}(\sigma_n(Tx)_{n \in \mathbb{Z}})\\
&=\widehat{\varphi}((\sigma_{n+1}(x)\theta(x)^{-1})_{n \in \mathbb{Z}})\\
&=\theta(x)\widehat{\varphi}(\tau(i(x)))\\
&=\theta(x)f(x),
\end{align*}
where we moved from the first line to the second one by using Equation \eqref{eq:sigma:morphism}, then we passed from the second line to the third one exploiting the $\mathcal{G}$-equivariance of $\widehat{\varphi}$ and we concluded by using the $\tau$-invariance. 

To prove the existence of an inverse, if we start with a function $f:X \rightarrow V$, we can set
$$
\widehat{\varphi}:\Omega \rightarrow V, \ \ \widehat{\varphi}(j(x,g))=g \cdot f(x),
$$
where we are tacitly exploiting the fact that $j$ is a Lebesgue isomorphism between $\Omega$ and $X{}_q \ast_s \mathcal{G}$. We need to show that $\varphi$ is $\mathcal{G}$-equivariant and $\tau$-invariant. We start with the $\mathcal{G}$-action: let $h \in \mathcal{G}$ so that it makes sense to consider
\begin{align*}
\widehat{\varphi}(h\cdot j(x,g))&=\widehat{\varphi}(j(x,hg))\\
&=hgf(x)\\
&=h\widehat{\varphi}(j(x,g)), 
\end{align*}
and the $\mathcal{G}$-equivariance is proved. We now pass to the $\tau$-invariance. 
\begin{align*}
\widehat{\varphi}(\tau j(x,g))&=\widehat{\varphi}(j(Tx,g\theta(x)^{-1}))\\
&=g \theta(x)^{-1}f(Tx)\\
&=gf(x)=\widehat{\varphi}(j(x,g)),
\end{align*}
where in the first line we exploited the action of $\tau$ on the image of $j$ and we concluded using the fact that $f$ is $\theta$-equivariant. In this way we proved the existence of the desired bijections. The fact that they are natural and compatible with projections is a computation left to the reader. 
\end{proof}

\begin{thm}\label{thm:metrically:ergodic}
Let $(E,\eta)$ be the boundary of random walks on a discrete ergodic groupoid $(\mathcal{G},\nu)$ driven by a standard probability space $(X,m)$. Let $(E_\pm,\eta_\pm)$ be the future and past boundaries, respectively. The projections $\pi_\pm:(E,\eta) \rightarrow (E_\pm,\eta_\pm)$ are relatively isometrically ergodic. 
\end{thm}

\begin{proof}
The proof is analogous to the one by Bader and Furman \cite[Theorem 3.3]{BF:apafi}. We only prove the statement for the projection $\pi_+$, since the proof for $\pi_-$ is the same. 

Let $r:V \rightarrow U$ be a measurable $\mathcal{G}$-map with a fiberwise isometric $\mathcal{G}$-action (see Section \ref{sec:boundaries}). We consider the commutative diagram
\begin{center}
\begin{tikzcd}
  E \arrow[rr, "F"] \arrow[d, "\pi_+"] && V \arrow[d, "r"]\\
  E_+ \arrow[rr, "f"] && U,
  \end{tikzcd}
\end{center}
made by $\mathcal{G}$-maps and $\mathcal{G}$-equivariant Borel maps. By Theorem \ref{teor:correspondence:EX} there exist $\theta$-equivariant functions $F':X \rightarrow V$ and $f':X_+ \rightarrow U$ so that we can replace the previous diagram with the following one
\begin{center}
\begin{tikzcd}
  X \arrow[rr, "p_+ \ast F'"] \arrow[d, "p_+"] && X_+ \ast V  \arrow[d, "\mathrm{id} \ast r"] \\
  X_+ \arrow[rr, "\mathrm{id} \ast f'"] && X_+ \ast U.
  \end{tikzcd}
\end{center}
Here the fiber products are made with respect to the natural anchor maps. We have an action of $\mathbb{N}$ on $X_+ \ast V$ given by 
$$
n(x,v):=(T_+^nx,\sigma_n(x)v).
$$
The same holds for $X_+ \ast U$. Since $X$ is the natural extension of both $X_+$ and $X_-$, the maps $p_\pm:X \rightarrow X_\pm$ are relatively isometrically ergodic by Proposition \ref{prop:natural:ext}. As a consequence, there exists a lift $g:X_+ \rightarrow V$ such that $r \circ g=f'$ and $g \circ p_+=F'$. Again by Theorem \ref{teor:correspondence:EX}, the function $g$ corresponds to a function $\Phi:E_+ \rightarrow V$ such that $r \circ \Phi =f$ and $\Phi \circ \pi_+=F$, namely $\pi_+$ is relatively isometrically ergodic. This concludes the proof. 
\end{proof}

In the next section we will actually need a slight modification of the previous result.

\begin{thm}\label{thm:correspondence:sections}
Let $(E,\eta)$ be the boundary of random walks on a discrete ergodic groupoid $(\mathcal{G},\nu)$ driven by a standard probability space $(X,m)$. Let $(E_\pm,\eta_\pm)$ be the future and past boundaries, respectively. Let $\mathcal{F}$ be a measurable $\mathcal{G}$-bundle of Banach spaces on $E$ with separable predual and induced dual structure. If we call $i_0:X \rightarrow E$ the composition of $\beta \circ i$, we have a bijection 
$$
\Psi:\mathrm{L}^{\infty}(E,\mathcal{F})^{\mathcal{G}} \rightarrow \mathrm{L}^\infty(X,i_0^\ast \mathcal{F})^\theta. 
$$
In a similar way, if the bundle is considered on $E_\pm$, we have bijections
$$
\Psi_\pm:\mathrm{L}^\infty(E_\pm,\mathcal{F})^\mathcal{G} \rightarrow \mathrm{L}^\infty(X_\pm,i_{0,\pm}^\ast \mathcal{F})^\theta. 
$$
\end{thm}

The proof is analogous to the one of Theorem \ref{teor:correspondence:EX} and we omit it. 

\subsection{Amenability and boundary pairs}\label{sec:amen:pairs} In this section we conclude the proof that $(E,E_\pm,\pi_\pm)$ is a boundary system for $(\mathcal{G},\nu)$. It remains to show that the spaces $E,E_\pm$ are amenable. 

\begin{thm}\label{thm:E:amenable}
Let $(E,\eta)$ be the boundary of random walks on a discrete ergodic groupoid $(\mathcal{G},\nu)$ driven by a standard probability space $(X,m)$. Let $(E_\pm,\eta_\pm)$ be the future and past boundaries, respectively. Then the semidirect groupoids $\mathcal{G} \ltimes E$, $\mathcal{G} \ltimes E_\pm$ are amenable. 
\end{thm}

\begin{proof}
We will verify the amenability of the groupoids using Definition \ref{def:groupoid:amenable}. We will do the proof only in the case of $E$, since the proof for $E_\pm$ is similar. 

Let $\mathcal{F}$ be a measurable $\mathcal{G}$-bundle of Banach spaces on $E$ with separable predual and induced dual structure. We consider a measurable $\mathcal{G}$-field $\mathcal{K}:=\{C_b\}_{b \in E}$, where each $C_b \subset B_1(0) \subset F_b$ is a weak-${}^\ast$ compact convex set. We need to find an essentially bounded section $f$ of $\mathcal{K}$ which is $\mathcal{G}$-equivariant, namely $g f(g^{-1}b)=f(b)$ with $b \in E$. 

Let $i_0^\ast \mathcal{F}$ be the pullback bundle over $X$, where $i_0:X \rightarrow E$ is obtained by composing $i:X \rightarrow \Omega$ with the quotient projection. We define the set
$$
\Sigma:=\{ f \in \mathrm{L}^\infty(X,i_0^\ast \mathcal{F}) \ | \ f(x) \in C_{i_0(x)}, \ \textup{for almost every} \ x \in X\}. 
$$
By \cite[Proposition 4.2.2]{delaroche:renault:libro}, the latter is a non-empty weak-${}^\ast$ compact convex subset of the unit ball in $\mathrm{L}^\infty(X,i_0^\ast \mathcal{F})$. Moreover we have a natural action of $\mathbb{N}$ on $\Sigma$ generated by the element
$$
(\lambda \cdot f)(x):=\theta^{-1}(x)f(Tx).
$$
The latter operator is weak-${}^\ast$ continuous. Indeed, if $\mathcal{F}^\flat$ is the predual bundle of $\mathcal{F}$, we have an operator defined on the space of integrable sections $\mathrm{L}^1(X,i_0^\ast \mathcal{F}^\flat)$ given by 
$$
(\lambda^\flat h)(x)=\theta(T^{-1}x)h(T^{-1}x),
$$
such that $\lambda$ is precisely its dual operator. 

By the amenability of $\mathbb{N}$ and by Markov-Kakutani fixed-point theorem \cite[Theorem 4.1.2]{zimmer:libro}, there must exist a fixed point in $\Sigma$, namely an essentially bounded $\theta$-equivariant section of $i_0^\ast\mathcal{K}$. By Theorem \ref{thm:correspondence:sections} there must exist an essentially bounded $\mathcal{G}$-equivariant section of $\mathcal{K}$. This concludes the proof. 
\end{proof}

We are finally ready to prove the first main result of the paper. 

\begin{rec_thm}[\ref{intro_thm:boundary:system}]
Let $(E,\eta)$ be the boundary of random walks on a discrete ergodic groupoid $(\mathcal{G},\nu)$ driven by a standard probability space $(X,m)$. Let $(E_\pm,\eta_\pm)$ be the future and past boundaries with projections $\pi_\pm:E \rightarrow E_\pm$, respectively. Suppose that condition \textup{(APF)} is satisfied. Then $(E,E_\pm,\pi_\pm)$ is a boundary system for $(\mathcal{G},\nu)$. As a consequence, $E_\pm$ is a boundary pair for $(\mathcal{G},\nu)$.
\end{rec_thm}

\begin{proof}
The groupoids $\mathcal{G} \ltimes E, \mathcal{G} \ltimes E_\pm$ are amenable by Theorem \ref{thm:E:amenable}. The fact that $\pi_\pm$ are relatively isometrically ergodic is the content of Theorem \ref{thm:metrically:ergodic}. Finally the map $\Pi: E \rightarrow E_+\ast E_-, \  \Pi(b)=(\pi_+(b),\pi_-(b))$ is measure class preserving by condition (APF). This concludes the proof. 
\end{proof}

\begin{oss}\label{oss:X:ergodic}
By assuming condition (APF), we proved that $(E,E_\pm,\pi_\pm)$ form a boundary system. An immediate consequence of \cite[Proposition 3.7(ii)]{sarti:savini:boundaries} is that $E_\pm$ are metrically ergodic spaces. Moreover, since the map $E \rightarrow E_+ \ast E_-$ is measure-class preserving, by Theorem \ref{teor:correspondence:EX}, we have that $(X,m)$ and $(X_\pm,m_\pm)$ must be ergodic systems.
\end{oss}

\begin{rec_cor}[\ref{intro_cor:boundary:maps}]
Let $(E_\pm,\eta_\pm)$ be the future and past boundaries of random walks on a discrete ergodic groupoid $(\mathcal{G},\nu)$ driven by a standard probability space $(X,m)$. Suppose that condition \textup{(APF)} is satisfied. Given a measurable Zariski dense representation $\rho:\mathcal{G} \rightarrow H$ into a semisimple connected Lie group with trivial center and no compact factors, there exist two boundary maps $\psi_\pm:E_\pm \rightarrow H/P$, where $P<H$ is a minimal parabolic subgroup. Additionally, those maps are transverse. 
\end{rec_cor}

\begin{proof}
Since $E_\pm$ is a boundary pair for the ergodic groupoid $(\mathcal{G},\nu)$, the existence of the boundary maps $\psi_\pm:E_\pm \rightarrow H/P$ is guaranteed by Theorem \ref{thm:boundary:maps}. The fact that those maps are transverse is precisely the statement of Proposition \ref{prop:boundary:transverse}. 
\end{proof}

\section{Groupoid actions on compact convex spaces}\label{sec:compact:convex:spaces}

\subsection{Compact convex spaces and barycenters} Let $Q$ be a metrizable compact convex space with enough affine functionals to separate points. We denote by $\mathrm{Aff}(Q)$ the group of affine homeomorphisms of $Q$. Endowed with the compact-open topology, $\mathrm{Aff}(Q)$ becomes a Polish group. 

\begin{es}
Let $B$ be a separable Banach space. Any weak-${}^\ast$ closed convex subset $Q$ of a closed ball in the dual space $B^\ast$ is compact with respect to the weak-${}^\ast$ topology. For instance, if $M$ is a compact metrizable space, we can take as $Q=\mathcal{M}^1(M)$ the space of probability measures on $M$.  
\end{es}

Given a compact convex space $Q$, let $m \in \mathcal{M}^1(Q)$ be a probability measure. By the density of measures with finite support, we can define the \emph{barycenter} of $m$ as the unique point $q_0=\mathrm{bar}(m) \in Q$ such that
$$
\lambda(q_0)=\int_Q \lambda(q)dm(q),
$$
for any $\lambda \in Q^\ast$ in the affine dual. In this way we obtain a map
$$
\mathrm{bar}:\mathcal{M}^1(Q) \rightarrow Q, 
$$
which is continuous and $\mathrm{Aff}(Q)$-equivariant.

Given a standard probability space $(X,\mathcal{X},m)$ and a measurable function $f:X \rightarrow Q$, we denote by 
$$
\int_X f(x)dm(x):=\mathrm{bar}(f_\ast m),
$$
the barycenter of the pushforward measure. Given a sub-$\sigma$-algebra $\mathcal{F} \subset \mathcal{X}$, we can define the \emph{expected value of $f$ subordinate to $\mathcal{F}$}. Let $(Y,\mathcal{Y},n)$ be the factor of $(X,\mathcal{X},m)$ associated to the sub-$\sigma$-algebra $\mathcal{F}$ with projection $p:X \rightarrow Y$. Since $p_\ast(m)=n$, there exists a disintegration $\{m_y\}_{y \in Y}$ of the measure $m$ with respect to $n$. As a consequence, we can define
$$
\mathbb{E}[f|\mathcal{F}]:Y \rightarrow Q, \ \ \ \mathbb{E}[f| \mathcal{F}](y):=\mathrm{bar}(f_\ast m_y)=\int_X f(x)dm_y(x). 
$$
Recall that the space of (classes of) measurable functions $\mathrm{L}^0(X,\mathcal{M}^1(Q))$ is convex and compact, being a closed subset of the unit ball in $\mathrm{L}^\infty_{\mathrm{w}^\ast}(X,\mathcal{M}(Q))$, where $\mathcal{M}(Q)$ is the space of signed measures on $Q$ endowed with the total variation norm and $\mathrm{L}^\infty_{\textup{w}^\ast}(X,\mathcal{M}(Q))$ is equipped with the weak-${}^\ast$ topology. Additionally, the existence of the barycenter map 
$$
\mathrm{bar}:\mathrm{L}^0(X,\mathcal{M}^1(Q)) \rightarrow \mathrm{L}^0(X,Q), \ \ \ \mathrm{bar}(\varphi)(x):=\mathrm{bar}(\varphi(x)),
$$
guarantees that the space $\mathrm{L}^0(X,Q)$ is convex and compact as well. 

\subsection{Groupoid actions on convex spaces} Until the end of the section we are going to fix the following:

\begin{setup}\label{setup:convex:actions}
We are going to assume that
\begin{itemize}
\item $(\mathcal{G},\nu)$ is a discrete ergodic groupoid;
\item $(X,m)$ is a standard probability space with a $\mathbb{Z}$-action generated by the automorphism $T:X \rightarrow X$;
\item $\theta:X \rightarrow \mathcal{G}$ is a compatible map, with $q=s \circ \theta:X \rightarrow \mathcal{G}^{(0)}$;
\item $p_+:(X,m) \rightarrow (X_+,m_+)$ is the projection on the positive factor $X_+$ of $X$ (see Section \ref{sec:data:driven:walks});
\item $Q$ is a metrizable compact convex space with an affine measurable action $r:\mathcal{G} \rightarrow \mathrm{Aff}(Q)$.
\end{itemize}
\end{setup}

For $n \in \mathbb{Z}$, we still denote by $\sigma_n:X \rightarrow \mathcal{G}$ the cocycle generated by $\theta$. Recall that, if $p_+:(X,m) \rightarrow (X_+,m_+)$ is the projection on the positive factor, we have a disintegration
$$
m=\int_{X_+} m_y dm_+(y). 
$$
\begin{defn}[Stationary map]\label{def:stationary:maps}
Retain the notation of Setup \ref{setup:convex:actions}. A map $\psi \in \mathrm{L}^0(X_+,Q)$ is \emph{stationary} if we have that
$$
\psi(y)=\int_X \theta(T^{-1}x)\psi(p_+(T^{-1}x))dm_y(x),
$$
where $\{m_y\}_{y \in X_+}$ is the disintegration of $m$ with respect to the positive factor and the right-hand side is given by the barycenter construction. We denote the subset of stationary maps by $\mathrm{L}^0_{\mathrm{stat}}(X_+,Q)$. 
\end{defn}

\begin{thm}\label{thm:stationarity}
Retain the notation of Setup \ref{setup:convex:actions}. We have a continuous affine identification 
$$
\Xi: \mathrm{L}^0(X,Q)^\theta \rightarrow \mathrm{L}^0_{\mathrm{stat}}(X_+,Q),
$$
given by 
\begin{equation}\label{eq:thm:stationarity}
\Xi(\psi):X_+ \rightarrow Q,  \ \ \ \Xi(\psi)(y)=\int_X \psi(x) dm_y(x). 
\end{equation}
\end{thm}

\begin{proof}
The proof is similar to the one of \cite[Theorem 3.6]{BF:apafi}. We outline the argument for the sake of completeness. We need to prove that $\Xi$ is well-defined, namely that $\varphi:=\Xi(\psi)$ is stationary.
If $\mathcal{F}$ is the sub-$\sigma$-algebra generated by $\theta$, we recall the notation 
$$
\mathcal{F}^\ell_n=\bigvee_{k=n}^\ell T^{-k}\mathcal{F}, \ \ \ell>n.
$$
In particular, we have that $\varphi=\mathbb{E}[\psi|\mathcal{F}_0^\infty]$. The fact that $\psi$ is $\theta$-equivariant can be rewritten as follows
$$
\psi=(\sigma_{-1})^{-1}\cdot ( \psi\circ T^{-1}). 
$$
In this way we obtain the following chain of equalities
\begin{align*}
\varphi&=\mathbb{E}[\psi|\mathcal{F}_0^\infty]=\mathbb{E}[\mathbb{E}[\psi|\mathcal{F}_{-1}^\infty]|\mathcal{F}_0^\infty]\\
&=\mathbb{E}[\mathbb{E}[(\sigma_{-1})^{-1}\cdot (\psi\circ T^{-1})|\mathcal{F}_{-1}^\infty]|\mathcal{F}_0^\infty]\\
&=\mathbb{E}[(\sigma_{-1})^{-1} \cdot \left(\mathbb{E}[\psi|\mathcal{F}_0^\infty] \circ T^{-1} \right)|\mathcal{F}^\infty_0]=\mathbb{E}[(\sigma_{-1})^{-1} \cdot (\varphi \circ T^{-1})|\mathcal{F}_0^\infty],
\end{align*}
where we moved from the first line to the second one using $\theta$-equivariance, we passed from the second line to the third one exploiting the fact that $T^{-1}\mathcal{F}^\infty_{-1}=\mathcal{F}^\infty_0$ and $(\sigma_{-1})^{-1}$ is $\mathcal{F}^\infty_{-1}$-measurable, and we concluded using the definition of $\varphi$. The equation 
\begin{equation}\label{eq:stationarity:phi:expected}
\varphi=\mathbb{E}[(\sigma_{-1})^{-1} \cdot (\varphi \circ T^{-1})|\mathcal{F}_0^\infty]
\end{equation}
is precisely the definition of stationarity, hence we proved that $\Xi$ is well-defined (here, with an abuse of notation, we are viewing $\varphi$ as if it were defined on $X$).  

To prove that $\Xi$ is a bijection, we define its inverse. Given $\varphi \in \mathrm{L}^0_{\mathrm{stat}}(X_+,Q)$, still abusively viewed on $X$, we set 
$$\psi_n=(\sigma_{-n})^{-1} \cdot (\varphi \circ T^{-n}),$$ for $n \geq 0$. We want to show that the sequence $(\psi_n)_{n \in \mathbb{N}}$ satisfies the martingale property with respect to the collection of sub-$\sigma$-algebras $\mathcal{F}^\infty_{-n}$. By the cocycle condition, we have the following identity 
$$
\psi_{n+1}=(\sigma_{-n})^{-1} \cdot (\psi_1 \circ T^{-n}).
$$
From the previous equation, it follows that 
\begin{align*}
\mathbb{E}[\psi_{n+1}|\mathcal{F}^\infty_{-n}]&=(\sigma_{-n})^{-1} \cdot \mathbb{E}[\psi_1 \circ T^{-n} | T^{n} \mathcal{F}^\infty_0]\\
&=(\sigma_{-n})^{-1} \cdot (\mathbb{E}[\psi_1 | \mathcal{F}^\infty_0] \circ T^{-n})\\
&=(\sigma_{-n})^{-1} \cdot (\varphi \circ T^{-n})=\psi_n.
\end{align*}
In the previous chain of equalities we exploited that $(\sigma_{-n})^{-1}$ is $\mathcal{F}_{-n}^\infty$-measurable, we moved from the first line to the second one by using the compatibility of the conditional expectation with $T$ and we concluded by applying the stationarity of $\varphi$ (Equation \eqref{eq:stationarity:phi:expected}). As a consequence we get that the sequence $(\psi_n)_{n \in \mathbb{N}}$ is a martingale and we can apply \cite[Theorem 2.3]{BF:apafi} to obtain its limit $\psi:X \rightarrow Q$. 

Recalling the definition
$$
\psi_n=(\sigma_{-n})^{-1} \cdot (\varphi \circ T^{-n}),
$$
we can notice that 
\begin{equation}\label{eq:weak:star:limit}
\sigma_{-n}(x)^{-1} \varphi(T^{-n}x) \to \psi(x),
\end{equation}
for almost every $x \in X$. The relation $\psi_{n+1}=\sigma_{-1}(x)^{-1} \psi_n(T^{-1}x)$ implies that $\psi$ is $\theta$-equivariant. Thus we constructed the inverse of $\Xi$. As in \cite[Theorem 3.6]{BF:apafi}, those maps are both affine and continuous. 
\end{proof}

\section{Lyapunov spectrum and simplicity}\label{sec:simplicity}

Let $(X,\mathcal{X},T,m)$ be a dynamical system and consider a discrete ergodic groupoid $(\mathcal{G},\nu)$. Suppose we have a compatible map $\theta:X \rightarrow \mathcal{G}$. Given a semisimple connected Lie group $H$ with trivial center and no compact factors, we are going to focus our attention on the study of a measurable Zariski dense representation $\rho:\mathcal{G} \rightarrow H$ (for the notion of Zariski density see Section \ref{sec:alg:rep}).  Up to mapping $H$ inside some linear group $\mathrm{GL}(V)$ through a finite kernel morphism, we can endow $H$ with the pseudo-length function 
$$
| \ \cdot \ |: H \rightarrow [0,\infty), \ \ \ |h|:=\log\max(\lVert h \rVert, \lVert h^{-1} \rVert),
$$ 
where $\| \cdot  \|$ is the operator norm. If we denote by $F:X \rightarrow H$ the composition of $\rho \circ \theta$, we say that $\rho$ is $\theta$-\emph{integrable} if
$$
\int_X |F(x)|dm(x) < \infty. 
$$
The notion is well-defined in virtue of \cite[Lemma 5.13]{BF:apafi}. 

If $\mathfrak{h}$ is the Lie algebra associated to $H$, we fix a maximal split abelian subalgebra $\mathfrak{a} \subset \mathfrak{h}$ with positive Weyl chamber $\mathfrak{a}^+$. Given a maximal compact subgroup $K<H$, the \emph{Cartan projection} $\kappa:H \rightarrow \mathfrak{a}^+$ allows us to write any element $h \in H$ as $h=k_1\mathrm{exp}(\kappa(h))k_2$, where $k_1,k_2 \in K$. By Kingman' Subadditive Ergodic Theorem \cite[Theorem 5.17]{BF:apafi} we can define
$$
\Lambda_F:= \lim_{n \to \infty} \frac{1}{n}\kappa(F_n(x)) \in \mathfrak{a}^+,
$$
where $F_n(x)$ is the cocycle generated by $F$. Equivalently $F_n(x):=\rho(\sigma_n(x))$, where $\sigma_n$ is the usual cocycle generated by $\theta$. We call $\Lambda_F$ the \emph{Lyapunov spectrum} of the map $F:X \rightarrow H$. We say that the Lyapunov spectrum is \emph{simple} if it lies in the interior of the positive Weyl chamber, namely $\Lambda_F \in \mathfrak{a}^{++}$. 

\begin{es}[Lyapunov spectrum for representations]\label{es:spectrum:representation}
Let $\rho:\mathcal{G} \rightarrow H$ be a measurable Zariski dense representation. We can choose as dynamical system the one constructed in Example \ref{es:fundamental:example}, namely the space of trajectories $(X,\pi^\infty,T)$. In this case the function $\theta:X \rightarrow \mathcal{G}$ boils down to the projection $\theta((\omega_i)_{i \in \mathbb{Z}})=\omega_0$. We will say that $\rho$ is \emph{integrable} if it is integrable with respect to $\theta$. In this context we will simply refer to the \emph{Lyapunov spectrum associated to $\rho$}. 
\end{es}

Assume now that condition (APF) is satisfied and let $(E,E_\pm,\pi_\pm)$ be the boundary system associated to the space of random walks on $(\mathcal{G},\nu)$ driven by $(X,m)$ given by Theorem \ref{intro_thm:boundary:system}. Let $(X_\pm,m_\pm)$  be the positive and negative factors of $(X,m)$ associated to $\theta$. Recall that $(X,m)$ and $(X_\pm,m_\pm)$ are all ergodic systems by Remark \ref{oss:X:ergodic}. If we fix a minimal parabolic subgroup $P<H$, by Corollary \ref{intro_cor:boundary:maps} there exist two boundary maps $f_\pm:E_\pm \rightarrow H/P$ for $\rho$ that are transverse. By the correspondence stated in Theorem \ref{teor:correspondence:EX}, there exists a measurable map
$$
\varphi_-:X_- \rightarrow H/P,
$$
which is $F$-equivariant. By viewing $H/P$ inside the space of probability measures $\mathcal{M}^1(H/P)$ as the subset of Dirac masses, Theorem \ref{thm:stationarity} states that the stationary map associated to $\varphi_-$ is given by 
\begin{equation}\label{eq:psi:station}
\psi:X_+ \rightarrow \mathcal{M}^1(H/P), \ \ \ \psi(y):=\int_X \delta_{\varphi_-(p_-(x))}dm_y(x),
\end{equation}
where $m=\int_{X_+}m_ydm_+(y)$ is the disintegration of the measure $m$ along $p_+$. We will first need the following technical result. 

\begin{lemma}\label{lem:zariski:support}
If $\psi \in \mathrm{L}^0_\mathrm{stat}(X_+,\mathcal{M}^1(H/P))$ is the stationary map defined by Equation \eqref{eq:psi:station}, then the support of $\psi(y)$ is Zariski dense in $H/P$, for almost every $y \in X_+$. 
\end{lemma}

\begin{proof}
By Chevalley's Theorem \cite[Proposition 3.1.3]{zimmer:libro}, there exists a real representation $\tau:H \rightarrow \mathrm{GL}(V)$ and a $H$-equivariant projective embedding
$$
\iota:H/P \rightarrow \mathbb{P}(V),
$$
for a suitable vector space $V$. For any given integer $d \geq 1$, we can consider the Veronese embedding
$$
\mathfrak{v}_d:\mathbb{P}(V) \rightarrow \mathbb{P}(\mathrm{Sym}^d(V)), \ \ \ [v] \mapsto [v^{\otimes d}],
$$
and compose it with $\iota$ to obtain the map
$$
\iota_d:H/P \rightarrow \mathbb{P}(\mathrm{Sym}^d(V)), \ \ \ \iota_d:=\mathfrak{v}_d \circ \iota. 
$$
If we denote by $V_d \subset \mathrm{Sym}^d(V)$ the linear subspace generated by the lines in the image of $\iota_d$, the equivariance of $\iota$ guarantees that $V_d$ is $H$-invariant and hence a $H$-module. 

We fix $d \geq 1$ and we define $\lambda_y:=(\iota_d)_\ast(\psi(y))$. For every $y \in X_+$, we denote by $W(y)$ the linear subspace of $V_d$ generated by the support of $\lambda_y$, so that $\lambda_y(\mathbb{P}(W(y)))=1$ and $W(y)$ is minimal with respect to the inclusion. The measurability of $\psi$ implies that the function
$$
W:X_+ \rightarrow \bigsqcup_{N=1}^{\mathrm{dim}(V_d)} \mathrm{Gr}(N,V_d), \ \ \ y \mapsto W(y)
$$
is measurable. Additionally, the stationarity of $\psi$ implies that 
$$
\lambda_y=\int_X F(T^{-1}x)_\ast\lambda_{p_+(T^{-1}x)}dm_y(x),
$$
and, evaluating the previous equation on the subspace $\mathbb{P}(W(y))$, we obtain
$$
1=\int_X \lambda_{p_+(T^{-1}x)}(\mathbb{P}(F(T^{-1}x)^{-1}W(y))dm_y(x). 
$$
Since the argument inside the integral is bounded from above by $1$, we must have that it is actually equal to $1$ for almost $m_y$-every $x \in X$. The definition of $W(y)$, together with the usual disintegration argument, implies that 
\begin{equation}\label{eq:inclusion:subspaces}
F(T^{-1}x)W(p_+(T^{-1}x)) \subseteq W(p_+(x)),
\end{equation}
for almost $m$-every $x \in X$. We set $N(x):=\mathrm{dim}W(p_+(x))$. Equation \eqref{eq:inclusion:subspaces} implies that $N(T^{-1}x) \leq N(x)$, but since $T$ is measure preserving, both quantities must have the same integral and hence they must coincide. By Remark \ref{oss:X:ergodic} the space $(X,m)$ is ergodic, so $N$ must be essentially constant. In this way we obtain a $F$-equivariant map 
$$
W:X_+ \rightarrow \mathrm{Gr}(N,V_d), \ \ \ y \mapsto W(y). 
$$
Theorem \ref{teor:correspondence:EX} implies that there exists a $\mathcal{G}$-equivariant boundary map
$$
\mathcal{W}:E_+ \rightarrow \mathrm{Gr}(N,V_d) 
$$
associated to the map $W$. 

By the way we defined $\lambda_y$ we have that
$$
\lambda_y=\int_X \delta_{\iota_d(\varphi_-(p_-(x)))}dm_y(x). 
$$
Since $\lambda_y(\mathbb{P}(W(y)))=1$, we must have that
$$
\iota_d(\varphi_-(p_-(x))) \in \mathbb{P}(W(p_+(x))),
$$
for almost every $x \in X$. Again by the correspondence stated in Theorem \ref{teor:correspondence:EX}, we must have that
$$
\iota_d(f_-(\pi_-(b))) \in \mathbb{P}(\mathcal{W}(\pi_+(b))),
$$
for almost $\eta$-every $b \in E$. Condition (APF) implies that 
$$
\iota_d(f_-(b_-)) \in \mathbb{P}(\mathcal{W}(b_+)),
$$ 
for almost $(\eta_+\ast\eta_-)$-every $(b_+,b_-) \in E_+ \ast E_-$. Fubini's Theorem and \cite[Lemma 5.9]{sarti:savini:boundaries} force to have that 
$$
\iota_d(H/P) \subset \mathbb{P}(\mathcal{W}(b_+)),
$$ 
and, by the definition of $V_d$, we deduce that $V_d=\mathcal{W}(b_+)$ almost everywhere, which means that $V_d=W(y)$ on a subset $Y_d \subset X_+$ of full measure. Let $Y= \bigcap_{d \geq 1} Y_d$. For every $y \in Y$, we have shown that the support of $(\iota_d)_\ast(\psi(y))$ spans the space $V_d$, for every $d \geq 1$. 

Suppose by contradiction that the support $\mathrm{supp}(\psi(y))$, with $y \in Y$, lies in a proper algebraic subvariety of $H/P$. In this case there should exist some homogeneous polynomial of degree $D$ which vanishes on $\iota(\mathrm{supp}(\psi(y)))$ and not on $\iota(H/P)$. In this way we would obtain a nonzero linear functional on $V_D$ vanishing on every line contained in $\mathrm{supp}((\iota_D)_\ast\psi(y))$, yielding the desired contradiction, since $W(y)=V_D$. 
\end{proof}

We denote by $\Sigma^+$ the set of positive roots associated to $(\mathfrak{h},\mathfrak{a})$ and by $\Delta$ the set of simple roots. If $Z=Z_H(A)$ is the centralizer of $A$ in $H$ and $M=Z \cap K$, then $Z=MA^\circ$ and we define the map
\begin{equation}\label{eq:projection:H}
q:Z \rightarrow \mathfrak{a}, \ \ \ q(m \cdot \mathrm{exp}(X))=X. 
\end{equation}
If $\mathfrak{h}_\beta$ is the root space associated to a positive root $\beta \in \Sigma^+$, the \emph{opposite unipotent radical} $N^-$ is the Lie group with nilpotent Lie algebra defined by $\mathfrak{n}^-:=\bigoplus_{\beta \in \Sigma^+} \mathfrak{h}_{-\beta}$. For an element $X \in \mathfrak{n}^-$, we write
$$
X=\sum_{\beta \in \Sigma^+} X_{-\beta}
$$ 
to refer to its decomposition. Let $w_0$ be the longest element in the Weyl group. In the set of points opposite to $w_0P$ we can consider the set
\begin{equation}\label{eq:O:delta}
\mathcal{O}:=\{ \mathrm{exp}(X)P \ : \ X \in \mathfrak{n}^-, X_{-\beta} \neq 0, \ \forall \beta \in \Sigma^+\}
\end{equation}
which is a nonempty Zariski open subset of $H/P$. The following result is a modification of \cite[Lemma 5.3]{BF:apafi}.

\begin{lemma}\label{lemma:intorni:vk}
Let $C \subset \mathcal{O}$ be a nonempty compact subset. Then, there exists a sequence of open neighborhoods $(V_k)_{k \in \mathbb{N}}$ of the basepoint $eP$ such that, for every $z \in Z$, we have that
$$
zC \cap V_k \neq \varnothing \ \Rightarrow \ \alpha(q(z))>k \ \ \textup{for every $\alpha \in \Delta$}. 
$$
\end{lemma}

\begin{proof}
We fix an $\mathrm{Ad}(M)$-invariant Euclidean norm $\| \ \cdot \ \|$ on $\mathfrak{n}^-$. Since $C$ is compact, there must exist $c >0$ such that 
$$
\| X_{-\alpha} \| \geq c,
$$
for every $\mathrm{exp}(X)P \in C$ and every $\alpha \in \Delta$. 

For every $k \in \mathbb{N}$, we set
$$
V_k:=\{ \mathrm{exp}(Y)P \ | \ Y \in \mathrm{n}^-, \ \|Y_{-\alpha} \| <ce^{-k}, \ \forall \alpha \in \Delta\}. 
$$
Given an element $z \in Z$ written in the form $z=m \cdot \mathrm{exp}(H_0)$, we have that $q(z)=H_0$. Suppose now that $zC \cap V_k  \neq \varnothing$. There exists an element $X \in \mathfrak{n}^-$ such that $z \mathrm{exp}(X)P \in V_k$. We first observe that it holds
$$
z\mathrm{exp}(X)P=z\mathrm{exp}(X)z^{-1} zP=\mathrm{exp}(\mathrm{Ad}(z)X)P.
$$
The condition $\mathrm{exp}(\mathrm{Ad}(z)X)P \in V_k$ implies that 
$$
\|(\mathrm{Ad}(z)X)_{-\alpha}\| < ce^{-k}, 
$$
for all $\alpha \in \Delta$. Recall that $M$ centralizes $A$ and its action preserves the root spaces. As a consequence we obtain that
$$
ce^{-k} > \|(\mathrm{Ad}(z)X)_{-\alpha}\| =e^{-\alpha(H_0)}\|\mathrm{Ad}(m)X_{-\alpha}\|=e^{-\alpha(H_0)}\|X_{-\alpha}\|\geq ce^{-\alpha(H_0)}
$$
We thus obtain the following estimate
$$
\alpha(q(z))=\alpha(H_0) > k,
$$
for every $\alpha \in \Delta$. This concludes the proof.
\end{proof}

We are finally ready to prove the main theorem of the section:

\begin{rec_thm}[\ref{intro_thm:lyapunov}]
Let $(X,m)$ be a standard probability $\mathbb{Z}$-space and let $(\mathcal{G},\nu)$ be a discrete ergodic groupoid. Consider a compatible measurable map $\theta:X \rightarrow \mathcal{G}$ and a measurable Zariski dense representation $\rho:\mathcal{G} \rightarrow H$ into a connected semisimple Lie group with trivial center and no compact factors. Suppose that $\rho$ is $\theta$-integrable and condition \textup{(APF)} is satisfied. Define $F:=\rho \circ \theta$. Then the Lyapunov spectrum of $F$ is simple. 
\end{rec_thm}

\begin{proof}
Let $(E,E_\pm)$ be the boundary system constructed via Theorem \ref{intro_thm:boundary:system}. Consider the transverse boundary maps $f_\pm:E_\pm \rightarrow H/P$ given by Corollary \ref{intro_cor:boundary:maps}. By the discussion of Section \ref{sec:boundaries}, transversality implies that there exists a $\rho$-equivariant map 
$$
\Phi:E \rightarrow H/Z,
$$
satisfying 
$$
\mathbf{opp} \circ \Phi= (f_+ \circ \pi_+) \times (f_- \circ \pi_-),
$$
where $\mathbf{opp}:H/Z \rightarrow H/P \times H/P$ is the map $\mathbf{opp}(gZ)=(gw_0P,gP)$. The factorization is due to the compatibility of the measure classes for $\Phi$ which is guaranteed by condition (APF). By the correspondence stated in Theorem \ref{teor:correspondence:EX}, there exist two $F$-equivariant measurable maps
$$
\Upsilon:X \rightarrow H/Z, \ \ \ \varphi_-:X_- \rightarrow H/P, 
$$
such that $\varphi_- \circ p_-=\mathrm{proj}_- \circ \Upsilon$, where $p_-:X \rightarrow X_-$  and $\mathrm{proj}_-:H/Z \rightarrow H/P$ are the projections on the negative factor and on the second component $gZ \mapsto gP$, respectively. By viewing $H/P$ inside the space of probability measures $\mathcal{M}^1(H/P)$ as the subset of Dirac masses, we can write $\varphi_- \in \mathrm{L}^0(X_-,\mathcal{M}^1(H/P))^F$. Consider the stationary map $\psi \in \mathrm{L}^0_{\mathrm{stat}}(X_+,\mathcal{M}^1(H/P))$ defined by Equation \eqref{eq:psi:station}, namely
$$
\psi(y)=\int_X \delta_{\varphi_-(p_-(x))} dm_y(x),
$$
where $\{m_y\}_{y \in X_+}$ is the usual disintegration of $m$. By Lemma \ref{lem:zariski:support} we know that for almost every $y \in X_+$, the support of $\psi(y)$ is Zariski dense. 

Let $F_n:X \rightarrow H$ be the cocycle generated by the composition $\rho \circ \theta$ (or equivalently $F_n=\rho \circ \sigma_n$, where $\sigma_n$ is the cocycle generated by $\theta$). By the convergence obtained in Equation \eqref{eq:weak:star:limit}, we have that 
\begin{equation}\label{eq:limit:varphi-}
F_{-n}(x)_\ast^{-1} (\psi \circ p_+)(T^{-n}x) \to \delta_{\varphi_-(p_-(x))}.
\end{equation}

Since $\Upsilon:X \rightarrow H/Z$ is $F$-equivariant, we can find a measurable map $\ell:X \rightarrow H$ such that $\ell(x) \cdot \Upsilon(x)=eZ$ for almost every $x \in X$ and $\ell(T^nx)F_n(x)\ell(x)^{-1} \in Z$ for all $n \in \mathbb{Z}$ and almost every $x \in X$. It is sufficient to consider a measurable section $\widehat{\ell}:H/Z \rightarrow H$ \cite[Corollary A.8]{zimmer:libro} and define $\ell:=\iota \circ \widehat{\ell} \circ \Upsilon$, where $\iota:H \rightarrow H$ is the inversion map. Since $\varphi_- \circ p_- =\mathrm{proj}_- \circ \Upsilon$, we must have $\ell(x) \cdot \varphi_-(x)=eP$ for almost every $x \in X$. We define 
$$
D_n:X \rightarrow Z, \ \ \ D_n(x):=\ell(T^nx)F_n(x)\ell(x)^{-1}.
$$
If $q:Z \rightarrow \mathfrak{a}$ is the map $q(m \cdot \mathrm{exp}(X))=X$ defined by Equation \eqref{eq:projection:H}, set $D:=D_1$ and $h_n:=q \circ D_n$. 

Consider the map 
$$
\eta:X \rightarrow \mathcal{M}^1(H/P), \ \ \ \eta(x):=\ell(x)_\ast (\psi \circ p_+)(x).
$$
This map does not need to factor through $X_+$ anymore. Nevertheless, since it is obtained from $\psi \circ p_+$ by the action of $\ell$, it still satisfies the condition that the support of $\eta(x)$ is Zariski dense, for almost every $x \in X$. As a consequence, the support of $\eta(x)$ must intersect the Zariski open set $\mathcal{O}$ defined by Equation \eqref{eq:O:delta}, hence
\begin{equation}\label{O:positivity}
\eta(x)(\mathcal{O})>0
\end{equation}
for almost every $x \in X$. Moreover, Equation \eqref{eq:limit:varphi-} implies that 
\begin{align}\label{eq:D:convergence}
D_{-n}(x)^{-1}_\ast \eta(T^{-n}x)&=\left(\ell(x)F_{-n}(x)^{-1}\ell(T^{-n}x)^{-1}\right)_\ast(\ell(T^{-n}x)_\ast (\psi \circ p_+)(T^{-n}x))\\
&=\ell(x)_\ast \left(F_{-n}(x)^{-1}_\ast (\psi \circ p_+)(T^{-n}x)\right) \rightarrow \delta_{\ell(x) \cdot \varphi_-(x)}=\delta_{eP}. \nonumber
\end{align}

If we exhaust $\mathcal{O}$ and $H$ with an increasing sequence of compact sets, Equation \eqref{O:positivity} and continuity from below imply that there exist $\varepsilon > 0$, a compact set $C \subset \mathcal{O}$ and a compact set $K_0 \subset H$ such that
$$
X':=\{ x \in X \ | \ \eta(x)(C) > \varepsilon, \ \ \ \ell(x) \in K_0 \},
$$
is a measurable subset with positive measure, namely $m(X')>0$. We denote by $m'$ the renormalized restriction of $m$ to $X'$ and we define the \emph{return time} map as
$$
r:X' \rightarrow \mathbb{N}, \ \ \ r(x):=\min\{ k \geq 1 \ | \ T^{k}(x) \in X'\},
$$
which is measurable and well-defined by the Poincar\'e Recurrence Theorem. Let $T':X' \rightarrow X'$ be the induced map $T'(x):=T^{r(x)}x$. We call $(X',m',T')$ the \emph{induced system}. In a similar way, we have the following list of induced maps
$$
F':X' \rightarrow H, \ \ \ F'(x):=F_{r(x)}(x), 
$$
$$
D':X' \rightarrow Z, \ \ \ D'(x):=D_{r(x)}(x), 
$$
$$
h':X' \rightarrow \mathfrak{a}, \ \ \ h'(x):=q(D'(x)).
$$
Notice that we still have the following relation 
$$
D'(x)=D_{r(x)}=\ell(T^{r(x)}x)F_{r(x)}(x)\ell(x)^{-1}=\ell(T'x)F'(x)\ell(x)^{-1},
$$
as $x$ varies in $X'$. The function $F'$ is integrable. Indeed
$$
\int_{X'} |F'(x)|dm'(x)\leq \int_{X'} \sum_{j=1}^{r(x)-1} |F(T^jx)|dm'(x)=\frac{1}{m(X')}\int_X |F(x)|dm(x),
$$
where the latter is finite by the integrability assumption. By construction, the function $\ell$ remains in a compact set, so $|\ell( \ \cdot \ )|$ is bounded. Consequently $D'$ is integrable as well. By \cite[Lemma 6.3]{BF:apafi} we have that $\Lambda_{D'}=\Lambda_{F'}$, and by \cite[Lemma 6.2]{BF:apafi} it follows that 
$$
\Lambda_{F}=m(X')\Lambda_{F'}=m(X')\Lambda_{D'}. 
$$
Thus it is sufficient to prove that $\Lambda_{D'} \in \mathfrak{a}^{++}.$ 

By setting $r_n^\ast(x):=\sum_{j=1}^n r(T'^{-j}x)$, we have the following identities
$$
T'^{-n}(x)=T^{-r_n^\ast(x)}(x), \ \ \ D'_{-n}(x)=D_{-r^\ast_n(x)}(x).
$$
By considering the corresponding subsequences in Equation \eqref{eq:D:convergence}, we get that 
\begin{equation}\label{eq:D':convergence}
(D'_{-n}(x)^{-1})_\ast\eta(T'^{-n}x) \to \delta_{eP}.
\end{equation}
Consider now the sequence of open neighborhoods $(V_k)_{k \in \mathbb{N}}$ associated with the compact subset $C$ given by Lemma \ref{lemma:intorni:vk}. For a fixed value $k \in \mathbb{N}$, since $V_k$ contains $eP$ and it is open, the Portmanteau Theorem \cite[Theorem 2.1 (iv)]{Bil99} applied to Equation \eqref{eq:D':convergence} yields 
$$
\liminf_{n \to \infty} \eta(T'^{-n}x)(D'_{-n}(x)V_k) \geq \delta_{eP}(V_k)=1,
$$
which means that
\begin{equation}\label{eq:portmanteau}
\liminf_{n \to \infty} \eta(T'^{-n}x)(D'_{-n}(x)V_k)=1,
\end{equation}

On a full measure $T'$-invariant subset of $X'$ we have that
$$
\eta(T'^{-n}x)(C)> \varepsilon
$$
for every $n \geq 1$. By comparing the latter with Equation \eqref{eq:portmanteau} we obtain that
$$
\eta(T'^{-n}x)(C \cap D'_{-n}(x)V_k)  \geq \eta(T'^{-n}x)(C) + \eta(T'^{-n}x)(D'_{-n}(x)V_k) -1 >0, 
$$
when $n\geq n_0(k,x)$, for a suitable value $n_0(k,x)$. As a consequence, we must have that $D'_{-n}(x)^{-1}C \cap V_k \neq \varnothing$ and, by applying Lemma \ref{lemma:intorni:vk} we deduce that
$$
-\alpha(h'_{-n}(x))=\alpha(q(D'_{-n}(x)^{-1}))>k,
$$
for every $\alpha$ simple root in $\Delta$. To sum up, for a fixed $k \in \mathbb{N}$, for almost $m'$-every $x \in X'$, there exists $n_0(k,x)$ such that 
\begin{equation}\label{inequality:k}
-\alpha(h'_{-n}(x))=\alpha(q(D'_{-n}(x)^{-1}))>k,
\end{equation}
for $n \geq n_0$ and all $\alpha \in \Delta$. Taking the countable intersection of the full measure subsets on which Inequality \eqref{inequality:k} holds, we have that 
\begin{equation}\label{eq:limit:infty}
\lim_{n \to \infty} -\alpha(h'_{-n}(x))=+\infty,
\end{equation}
for almost every $x \in X'$ and all $\alpha \in \Delta$. 

We define the \emph{barycenter} $\Lambda'$ of $h'$ as the point such that
$$
\alpha(\Lambda')=\int_{X'} \alpha(h'(x))dm'(x), 
$$
for all $\alpha \in \Delta$. By applying \cite[Lemma 6.1]{BF:apafi}, Equation \eqref{eq:limit:infty} implies that 
$$
\alpha(\Lambda')=\int_{X'}\alpha(h'(x))dm'(x) > 0
$$
for every $\alpha \in \Delta$, which means that $\Lambda' \in \mathfrak{a}^{++}$. 

We conclude by showing that $\Lambda'$ is equal to $\Lambda_{D'}$. Birkhoff's Ergodic Theorem implies that 
$$
\lim_{n \to \infty} \frac{1}{n}h'_n(x)=\int_{X'} h'(x)dm'(x)=\Lambda'.
$$ 
Since $\Lambda'$ is in the positive Weyl chamber, for sufficiently large $n$ we must have that $q(D'_n(x)) \in \mathfrak{a}^{++}$. By \cite[Remark 5.6]{BF:apafi} the composition $q \circ D_n'$ must coincide with $\kappa \circ D'_n$, for all sufficiently large $n$. This implies that 
$$
\Lambda_{D'}=\lim_{n \to \infty} \frac{1}{n} \kappa(D'_n(x))=\lim_{n \to \infty} \frac{1}{n} q(D'_n(x))=\Lambda',
$$
and we can finally write the following chain of equalities
$$
\Lambda_F=m(X')\Lambda_{D'}=m(X')\Lambda'.
$$
This concludes the proof. 
\end{proof}

\begin{es}\label{es:simple:skew}
We denote by $\Gamma=\mathbb{F}_r$ the free group on $r$ generators $a_1,\ldots,a_r$ and we denote by $S=\{a_1^{\pm 1}, \ldots, a_r^{\pm 1} \}$ the symmetric generating set. Let $(Z,\zeta)$ be a standard probability space with a measure preserving ergodic $\Gamma$-action. 

For every $d \geq 2$ and all $i=1,\ldots,r$, consider a family of measurable maps
$$
\widetilde{A}_i:Z \rightarrow \mathrm{SL}(d,\mathbb{R}), 
$$
such that 
\begin{equation}\label{eq:A:integrable}
\int_Z \log \max( \| \widetilde{A}_i(z) \|, \| \widetilde{A}_i^{-1}(z)\|)d\zeta(z) <\infty.  
\end{equation}
We can compose the maps above with the projection on the projectivized linear group to obtain
$$
A_i:Z \rightarrow \mathrm{PSL}(d,\mathbb{R}),
$$
for all $i=1,\ldots,r$. Observe that for the functions $A_i$'s the integrability assumption given by Equation \eqref{eq:A:integrable} still holds, since the norm is unchanged by the multiplication of central elements. Given a generic element in $S$, we can set
$$
A_{a_i}(z):=A_i(z), \ \ \ A_{a_i^{-1}}(z):=A_i(a_i^{-1}z)^{-1}. 
$$
Since $\Gamma$ is freely generated by $a_1,\ldots,a_r$, the previous choices determine in a natural way a measurable representation 
$$
\rho:\Gamma \ltimes Z \rightarrow \mathrm{PSL}(d,\mathbb{R}). 
$$
satisfying $\rho(s,z)=A_s(z)$, for all $s \in S$ and almost every $z \in Z$. We are going to assume that $\rho$ is Zariski dense. 

Consider a standard probability space $(X,m)$ with a measure preserving $\mathbb{Z}$-action generated by an invertible transformation $T$ and fix a measurable map 
$$
f:X \rightarrow S \subset \Gamma.
$$
so that condition (APF) is satisfied by the group $\Gamma$ and the function $f$. Denote by $\sigma:\mathbb{Z} \ltimes X \rightarrow \Gamma, \ \sigma^f_n(x):=\sigma(n,x)$ the cocycle generated by $f$. 

By following Example \ref{es:skew:product}, we can construct the skew product $X \times Z$ with action generated by 
$$
T_f:X \times Z \rightarrow X \times Z, \ \ \ T_f(x,z):=(Tx,f(x)z). 
$$
The associated compatible map is given by 
$$
\theta:X \times Z \rightarrow \Gamma \times Z, \ \ \ \theta(x,z):=(f(x),z). 
$$
If we denote by $F=\rho \circ \theta$ the composition of the starting representation with the compatible map, the cocycle generated by $F$ is given by
\begin{align*}
F_n(x,z):&=F(T^{n-1}_f(x,z)) \cdot \ldots \cdot F(T_f(x,z)) \cdot F(x,z)\\
&=A_{f(T^{n-1}x)}(\sigma^f_{n-1}(x)z) \cdot \ldots \cdot A_{f(Tx)}(\sigma^f_1(x)z)\cdot  A_{f(x)}(z)
\end{align*}
By the integrability assumption given by Equation \eqref{eq:A:integrable}, we have that
$$
\int_{X \times Z} |F(x,z)|d(m \otimes \zeta)(x,z)= \sum_{s \in S} m(f^{-1}(s)) \int_Z  | A_s(z)| d\zeta(z) < \infty.  
$$
As a consequence the Lyapunov spectrum of $F$ is simple. If we denote by $s_i(M)$ the singular values of a matrix $M \in \mathrm{SL}(d,\mathbb{R})$, for $i=1,\ldots,d$, then those values are well-defined also in the quotient $\mathrm{PSL}(d,\mathbb{R})$. Corollary \ref{intro_cor:skew:product} implies that there exist real numbers
$$
\lambda_1 > \lambda_2 > \ldots > \lambda_d
$$
such that
$$
\lim_{n \to \infty}\frac{\log(s_i(F_n(x,z)))}{n}=\lambda_i,
$$
for all $i=1,\ldots,d$ and almost every $x \in X,z \in Z$. 
\end{es}

\bibliographystyle{amsalpha}
\bibliography{biblionote}
\end{document}